\documentclass[12pt]{article}

\usepackage[T1]{fontenc}
\usepackage{lmodern}
\usepackage{ytableau}
\usepackage{amsmath,amssymb,amsthm,extarrows}
\usepackage{mathrsfs}
\allowdisplaybreaks[4]
\numberwithin{equation}{section}
\usepackage{amsmath}
\usepackage{tikz} 
\usetikzlibrary{arrows.meta}
\usepackage{tikz}
\usepackage{amsmath}
\usetikzlibrary{arrows.meta, bending, calc}
\usepackage{amssymb,amsfonts,amsmath}
\usepackage{graphicx}
\usepackage{xcolor}
\usepackage{float}

\usepackage{tikz}
\usetikzlibrary{
	arrows.meta,
	backgrounds,
	calc,
	fit,
	positioning,
	decorations.pathreplacing
}

\usepackage{array}
\usepackage{booktabs}
\usepackage{multirow}
\usepackage{makecell}
\usepackage{adjustbox}

\usepackage{enumitem}
\usepackage{indentfirst}

\usepackage{hyperref}
\hypersetup{colorlinks=true,linkcolor=red,
	citecolor=green}

\renewcommand{\eqref}[1]{\hyperref[#1]{\textup{(\ref*{#1})}}}
\newcommand{\figpartref}[2]{\hyperref[#1]{\ref*{#1}(#2)}}

\theoremstyle{plain}
\newtheorem{theorem}{Theorem}[section]
\newtheorem{corollary}[theorem]{Corollary}
\newtheorem{proposition}[theorem]{Proposition}
\newtheorem{conjecture}[theorem]{Conjecture}
\newtheorem{lemma}[theorem]{Lemma}

\definecolor{handred}{RGB}{220,0,0}
\definecolor{handgreen}{RGB}{0,150,0}

\newcommand{\defterm}[1]{\emph{#1}}

\def\type{\mathsf{type}}

\renewcommand{\S}{\mathfrak{S}}
\newcommand{\I}{\mathcal{I}}
\newcommand{\T}{\mathcal{T}}
\newcommand{\ST}{\mathcal{ST}}
\newcommand{\OO}{\mathcal{O}}
\newcommand{\SO}{\mathcal{SO}}

\newcommand{\G}{G}

\newcommand{\EP}{\mathsf{EPeak}}
\newcommand{\Peak}{\mathsf{Peak}}
\newcommand{\Val}{\mathsf{Val}}

\newcommand{\std}{\mathsf{std}}
\newcommand{\emptyword}{\pi_{\varnothing}}

\definecolor{tone}{RGB}{6,85,114}
\definecolor{hot}{RGB}{148,60,22}
\definecolor{ruleink}{RGB}{69,87,97}
\tikzset{
	arrow/.style={-{Stealth[length=4.1pt,width=3.6pt]},semithick},
	cell/.style={draw=ruleink,line width=.37pt},
	border/.style={draw=tone,line width=1.22pt},
	dot/.style={fill=black},
	lab/.style={font=\small,fill=white,inner sep=1.3pt}
}

\newcommand{\yscale}{1.72mm}

\newcommand{\coldcell}[2]{\fill[tone!25] (#1-1,#2-1) rectangle (#1,#2);}
\newcommand{\Yempty}[1]{%
	\node[font=\footnotesize,fill=white,inner sep=.5pt,text=ruleink]
		at (#1) {$\varnothing$};
}
\newcommand{\Yat}[5]{%
	\begin{scope}[shift={(#1)}]
		\begin{scope}[x=\yscale,y=\yscale,shift={({-#2/2},{-#3/2})}]
			\fill[white] (-.26,-.26) rectangle ({#2+.26},{#3+.26});
			#5
			\foreach \ylen [count=\yy] in {#4}{
				\draw[black!84,line width=.34pt] (0,\yy-1) rectangle (\ylen,\yy);
				\ifnum\ylen>1\relax
					\foreach \xx in {2,...,\ylen}{
						\draw[black!84,line width=.34pt] (\xx-1,\yy-1)--(\xx-1,\yy);
					}
				\fi
			}
		\end{scope}
	\end{scope}
}

\begin{document}
	\begin{center}
		{\Large\bfseries
			Modified growth diagrams and exterior peaks on pattern-avoiding transversals}
	\end{center}
	
	\begin{center}
		{\small  Yongzhou Wen,  Lintong Wang, 
			Sherry H.F. Yan$^{*}$}\\[4pt]
		
		Department of Mathematics, Zhejiang Normal University\\
		Jinhua 321004, P.R. China
	\end{center}
	
	\begingroup
	\renewcommand{\thefootnote}{\fnsymbol{footnote}}
	\footnotetext[1]{Corresponding author.\\
		\emph{E-mail addresses:} 
		xxgz771@zjnu.edu.cn (Y. Wen), WangLT@zjnu.edu.cn (L. Wang), 
		hfy@zjnu.cn (S.H.F. Yan).}
	\endgroup
	
	\vskip0.1in
	\noindent\textbf{Abstract.}
	  Let $\T_\lambda(\sigma)$   and  $\ST_\lambda(\sigma)$
	 denote the sets of $\sigma$-avoiding
	transversals and $\sigma$-avoiding symmetric transversals of 
	a Young diagram $\lambda$, respectively.  For $k\geq 3$, let $J_k=k\cdots21$ and $F_k=J_{k-1}\oplus1$, where $\oplus$ denotes the direct
	sum of permutations. Backelin, West and  Xin
	proved that
	$|\T_\lambda(J_k\oplus\tau)|=|\T_\lambda(F_k\oplus\tau)|$  for any Young diagram $\lambda$  and any permutation $\tau$.  Subsequently, Bousquet-M\'elou and Steingr\'{\i}msson   established its  analogue for symmetric transversals.
	 In this paper, we are mainly concerned
	with the distribution of the exterior peak set on
	pattern-avoiding transversals. In particular, by modifying
	Fomin's construction of  growth diagrams, we construct an
	exterior peak set preserving bijection between $\T_\lambda(J_k)$
	and $\T_\lambda(F_k)$. Interestingly,  
	our bijection commutes with the operation of taking inverses. This enables us
	to show that the exterior peak set is equidistributed over
	  $\ST_\lambda(J_k\oplus\tau)$  and  $\ST_\lambda(F_k\oplus\tau)$
	for any permutation $\tau$ and  
 any self-conjugate Young diagram $\lambda$,  thereby confirming   a recent conjecture posed by Zhou and Yan. 
	As  an application, our bijection  enables  us to prove that  reverse alternating involutions of length
	$n$ avoiding the pattern $J_k\oplus\tau$ are equinumerous
	with those avoiding the pattern $F_k\oplus\tau$ for any
	nonempty pattern $\tau$,  paralleling the result
	of Backelin, West and  Xin for permutations and  the result of
	Bousquet-Mélou and Steingrímsson for involutions.
	

\section{Introduction}\label{sec:intro}

Let $\S_n$ denote the set of permutations of $[n]=\{1,2,\ldots,n\}$.
A permutation $\pi=\pi_1\pi_2\cdots\pi_n\in\S_n$ is said to be an
\defterm{involution} if $\pi=\pi^{-1}$. We say that $\pi$ is
\defterm{reverse alternating} if $\pi_1>\pi_2<\pi_3>\cdots$. A permutation $\pi$ is said to be a {\em reverse alternating involution} if it  is both an involution and a reverse alternating permutation. 
Let $\I_n$, $\mathcal{RA}_n$ and $\mathcal{RAI}_n$ denote the sets of
involutions, reverse alternating permutations and reverse alternating
involutions in $\S_n$, respectively.

 Recall that an index $i$ with $1<i<n$ is a
\defterm{peak} of $\pi$ if $\pi_{i-1}<\pi_i>\pi_{i+1}$.
With the convention $\pi_0=0$, an index $i$ with $1\leq i<n$
satisfying $\pi_{i-1}<\pi_i>\pi_{i+1}$ is called an \defterm{exterior peak}
of $\pi$. Denote by $\Peak(\pi)$ and $\EP(\pi)$ the sets of peaks
and exterior peaks of $\pi$, respectively. For example, we have
$\EP(1243)=\{3\}$ and $\EP(2143)=\{1,3\}$.
Peaks of permutations were studied by Stembridge~\cite{Stembridge},
and exterior peaks were introduced by Aguiar, Bergeron and
Nyman~\cite{ABN}.

Given a word $w$ with distinct letters, let $\std(w)$ be the
permutation obtained from $w$ by replacing its $i$-th smallest
letter by $i$. An \defterm{occurrence} of a pattern $\sigma\in\S_k$
in $\pi$ is a subsequence $\pi_{i_1}\pi_{i_2}\cdots\pi_{i_k}$ such
that $\std(\pi_{i_1}\pi_{i_2}\cdots\pi_{i_k})=\sigma$.
If there is such a subsequence, then $\pi$ is said to
\defterm{contain} $\sigma$. Otherwise, $\pi$ is said to
\defterm{avoid} $\sigma$. Given a pattern $\sigma$, let $\S_n(\sigma)$ denote the set
of $\sigma$-avoiding permutations in $\S_n$.
We will keep this notation also when $\S_n$ is replaced
by other subsets of $\S_n$. 
Pattern-avoiding permutations were considered by Knuth~\cite{Knuth}
in his work on stack sorting permutations and were first studied systematically
by Simion and Schmidt~\cite{SS}.

Given $\alpha=\alpha_1\cdots\alpha_k\in\S_k$ and
$\tau=\tau_1\cdots\tau_d\in\S_d$, the \defterm{direct sum} of
$\alpha$ and $\tau$ is defined by
\[
\alpha\oplus\tau=\alpha_1\cdots\alpha_k
(\tau_1+k)\cdots(\tau_d+k).
\]
Set $\alpha\oplus\emptyword=\alpha$, where $\emptyword$ denotes
the empty permutation.

Given a permutation statistic $\mathsf{st}$ and two patterns
$\alpha$ and $\beta$, we say that $\mathsf{st}$ is
equidistributed over $\S_n(\alpha)$ and $\S_n(\beta)$
for all $n\geq1$ if for each $n\geq1$ there exists a
bijection $f\colon\S_n(\alpha)\longrightarrow\S_n(\beta)$
such that $\mathsf{st}(\pi)=\mathsf{st}(f(\pi))$ for all
$\pi\in\S_n(\alpha)$. The inversion number and the major index for permutations, as well as the number of fixed points for involutions, have been studied in \cite{BloomMaj, DRS, DDJSS}. In this paper, we focus on the set-valued statistics $\Peak$ and $\EP$.

One motivation for studying exterior peak sets comes from the enumeration
of reverse alternating involutions avoiding a pattern of length four.
Let $M_m$ denote the $m$-th Motzkin number. Barnabei, Bonetti,
Castronuovo and Silimbani~\cite[Conjecture~12.2]{BBCS} conjectured,
in particular, that
\[
|\mathcal{RAI}_{2m}(3214)|=|\mathcal{RAI}_{2m+1}(3214)|=M_m
\]
for all $m\geq1$. The corresponding equalities for $2134$ were
proved in~\cite{BBCS,YWZ}. Thus, to establish the two conjectured
equalities, it suffices to show that
$|\mathcal{RAI}_n(3214)|=|\mathcal{RAI}_n(2134)|$ for all $n\geq1$.
Zhou and Yan~\cite{ZY} proved   the following  general result.

\begin{theorem}[{\cite[Theorem~1.4]{ZY}}]\label{thm:zy-rai}
		Let $n\geq1$. We have
		\[
		|\mathcal{RAI}_n(321\oplus\tau)|
		=|\mathcal{RAI}_n(213\oplus\tau)|
		\]
		for any nonempty pattern $\tau$.
	\end{theorem}

Let $I_k=12\cdots k$ and $J_k=k\cdots21$ for $k\geq1$,
and let $F_k=J_{k-1}\oplus1$ for $k\geq2$. For    $k\geq 2$ and any permutation $\tau$,
 Backelin, West and
Xin~\cite{BWX} proved that 
\begin{equation}\label{eq:pem-wilf}
	|\S_n(I_k\oplus\tau)|=|\S_n(J_k\oplus\tau)|=|\S_n(F_k\oplus\tau)|,
\end{equation}
where the first equality was conjectured    by  Babson and West~\cite{BabsonWest}. 
For involutions, Jaggard~\cite{Jaggard} proved
that for $k=2,3$ and any permutation $\tau$,
\begin{equation}\label{eq:involution-wilf}
	|\I_n(I_k\oplus\tau)|=|\I_n(J_k\oplus\tau)|.
\end{equation}
He further conjectured that~\eqref{eq:involution-wilf} holds
for  $k>3$. Bousquet-M\'elou and Steingr\'{\i}msson~\cite[Theorem~1]{BMS}
proved this conjecture by investigating  the bijection of Backelin,
West and Xin on transversals \cite{BWX}.  Since $F_3=213$ and $J_3=321$, it is natural to ask
whether Theorem~\ref{thm:zy-rai} holds with $321$ and
$213$ replaced by $J_k$ and $F_k$, respectively,
for $k>3$.
To answer this question, we shall prove a conjecture of
Zhou and Yan \cite{ZY} concerning exterior peaks on symmetric
transversals of Young diagrams.

We first recall some  necessary definitions and terminology.
 A \defterm{partition}
$\lambda=\lambda_1\lambda_2\cdots\lambda_\ell$ is a weakly decreasing
sequence of positive integers. Its \defterm{size} is
$|\lambda|=\lambda_1+\cdots+\lambda_\ell$. We identify $\lambda$
with its \defterm{Young diagram}, a left-justified array of squares
with $\lambda_j$ squares in row~$j$. Following
Krattenthaler~\cite{Kra}, we draw Young diagrams in French notation
when they are used as boards.  The square $(i,j)$ lies in column~$i$
and row~$j$, where the columns are numbered from left to right and
the rows from bottom to top. Reflecting  the Young diagram of $\lambda$ about its main
diagonal gives the Young diagram of the \defterm{conjugate}
partition $\lambda^T$. Thus $\lambda_i^T$ is the length of
column~$i$ of $\lambda$. If $\lambda=\lambda^T$, then $\lambda$ is
said to be \defterm{self-conjugate}. We define the partial order $\subseteq$ on partitions by Young  diagram inclusion.

A \defterm{transversal} of  shape $\lambda$ is a $01$-filling of   the Young diagram $\lambda$
with exactly one $1$ in each row and each column. Let $\T_\lambda$
denote the set of transversals of  shape $\lambda$. If $\lambda$ has $n$
columns, we represent a transversal by the permutation
$p=p_1p_2\cdots p_n$ for which $(i,p_i)$ contains a $1$ for all
$1\leq i\leq n$. Reflecting $p$ about the main diagonal of the Young diagram  $\lambda$ gives the
transversal $p^{-1}$ of  shape $\lambda^T$. For a self-conjugate Young diagram $\lambda$, a
transversal $p$ is said to be \defterm{symmetric} if $p=p^{-1}$.
Let $\ST_\lambda$ denote the set of symmetric transversals of shape 
$\lambda$. When $\lambda$ is the $n\times n$ square diagram,
the transversal corresponding to $p$ is called the
\defterm{permutation matrix} of $p$. In this case, $\T_\lambda$
and $\ST_\lambda$ can be identified with $\S_n$ and $\I_n$,
respectively.

Given $\sigma\in\S_k$, we say that $p$ \defterm{contains}
$\sigma$ if  there exist $R=\{r_1<r_2<\cdots<r_k\}$ and $C=\{c_1<c_2<\cdots<c_k\}$ such that every  square $(c_i,r_j)$ lies inside the board of $\lambda$, and the matrix restricted to rows $R$ and columns $C$ is the permutation matrix of $\sigma$.  
Otherwise, $p$ is said to \defterm{avoid} $\sigma$.
Denote by $\T_\lambda(\sigma)$ and $\ST_\lambda(\sigma)$ the
sets of $\sigma$-avoiding transversals and $\sigma$-avoiding
symmetric transversals of shape $\lambda$, respectively.

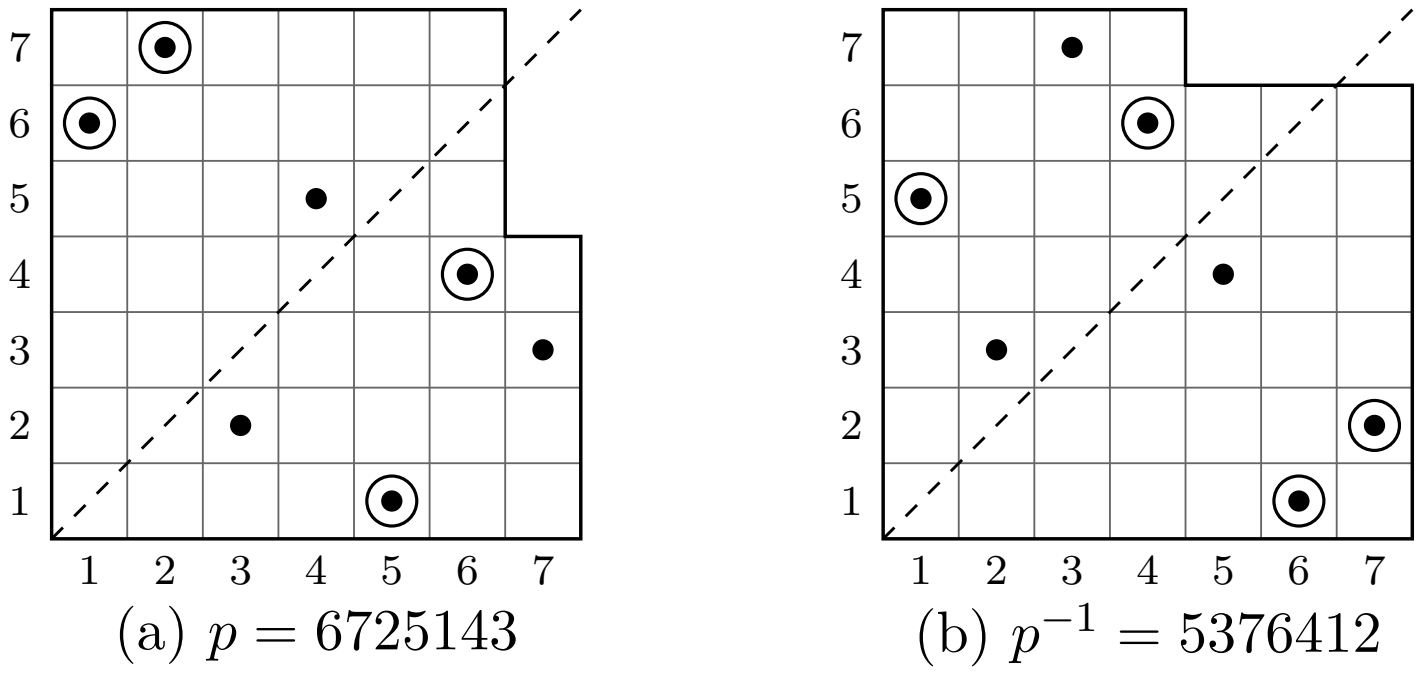
\begin{figure}[htbp]
		\centering
		\begin{tikzpicture}[
			x=5mm,y=5mm,
			original/.style={},
			transposed/.style={cm={0,1,1,0,(0,0)}},
			gridline/.style={black!60,line width=.35pt}]
			\foreach \offset/\panel/\tagtext in {
				0/original/{(a) $p=6725143$},
				11/transposed/{(b) $p^{-1}=5376412$}}{
				\begin{scope}[shift={(\offset,0)}]
					\begin{scope}[\panel]
						\foreach \j/\len in {1/7,2/7,3/7,4/7,5/6,6/6}
						\draw[gridline] (0,\j)--(\len,\j);
						\foreach \i in {1,...,6}
						\draw[gridline] (\i,0)--(\i,7);
						\draw[line width=.65pt]
						(0,0)--(7,0)--(7,4)--(6,4)
						--(6,7)--(0,7)--cycle;
						
						\draw[dashed,line width=.55pt] (0,0)--(7,7);
						
						\foreach \j [count=\i] in {6,7,2,5,1,4,3}
						\fill (\i-.5,\j-.5) circle[radius=2pt];
						\foreach \i/\j in {1/6,2/7,5/1,6/4}
						\draw[line width=.6pt]
						(\i-.5,\j-.5) circle[radius=4.7pt];
					\end{scope}
					
					\foreach \i in {1,...,7}{
						\node[font=\scriptsize] at (\i-.5,-.42) {$\i$};
						\node[font=\scriptsize] at (-.42,\i-.5) {$\i$};
					}
					\node[font=\small] at (3.5,-1.27) {\tagtext};
				\end{scope}
			}
		\end{tikzpicture}
		\caption{ The  transversals   $p$ and $p^{-1}$.}
		\label{fig:transversals}
	\end{figure}

For example, Fig.~\ref{fig:transversals} shows the transversal
$p=6725143$ of shape $\lambda=7777666$ and its transpose
$p^{-1}=5376412$ of shape $\lambda^T=7777774$. The circled $1$'s
in each diagram form an occurrence of $3412$. Notice that the
subsequence $6543$ of $p$ does not give an occurrence of $4321$
in the transversal, since the square $(7,6)$ does not belong
to $\lambda$. In fact, $p$ avoids $J_4$.

For transversals, the definition of a peak involves the lengths
of the columns as well as the positions of the $1$'s.
Following Yan, Wang and Zhou~\cite{YWZ}, we call an index $i$
with $1<i<n$ a \defterm{peak} of $p$ if
$p_{i-1}<p_i>p_{i+1}$ and
$\lambda^T_{i-1}=\lambda^T_i=\lambda^T_{i+1}$.
Following Zhou and Yan~\cite{ZY}, we call an index $i$ with
$1\leq i<n$ an \defterm{exterior peak} of $p$ if the same two
conditions hold, with the conventions $p_0=0$ and
$\lambda^T_0=\lambda^T_1$. We use $\Peak(p)$ and $\EP(p)$
as before. In Fig.~\figpartref{fig:transversals}{a}, we have
$p_5<p_6>p_7$, but $6\notin\Peak(p)$ since columns $6$ and $7$
have different lengths. Thus $\Peak(p)=\EP(p)=\{2,4\}$.
For the transversal in Fig.~\figpartref{fig:transversals}{b},
we have $\Peak(p^{-1})=\{3\}$ and $\EP(p^{-1})=\{1,3\}$.

The use of transversals in the study of pattern-avoiding permutations goes
back to West~\cite{West}.  
Zhou and Yan refined Jaggard's result  \cite[Theorem 3.1]{Jaggard} by taking the exterior peak
set   into account.

\begin{proposition}[{\cite[Theorem~3.9]{ZY}}]\label{prop:extension}
		Let $\alpha$ and $\beta$ be involutions. Suppose that for every
		self-conjugate Young diagram $\mu$ there is a bijection between
		$\ST_\mu(\alpha)$ and $\ST_\mu(\beta)$ preserving the exterior
		peak set (resp.\ the peak set). Then for any permutation $\tau$
		and any self-conjugate Young diagram $\lambda$, there is a
		bijection between $\ST_\lambda(\alpha\oplus\tau)$ and
		$\ST_\lambda(\beta\oplus\tau)$ preserving the exterior peak
		set (resp.\ the peak set).
	\end{proposition}

Backelin, West and Xin~\cite{BWX}
proved that 
\begin{equation}\label{eq:Jk-Fk-dirst}
|\T_{\lambda}(I_k\oplus \tau)|=|\T_{\lambda}(J_k\oplus \tau)|=|\T_{\lambda}(F_k\oplus \tau)|
\end{equation}
for   $k\geq 2$ and any permutation $\tau$ by 
constructing 
 a bijection $\phi^*$ between $\T_\lambda(F_k)$ and
$\T_\lambda(J_k)$.  
For symmetric transversals, 
Bousquet-M\'elou and Steingr\'{\i}msson~\cite[Theorem~7]{BMS}  showed that the map $\phi^{*}$ commutes with the operation of taking  inverses, thereby proving
that
for any self-conjugate Young diagram $\lambda$ and any permutation $\tau$,   
\begin{equation}\label{eq:Jk-Fk}
	|\ST_\lambda(J_k)|=|\ST_\lambda(F_k)|,
\end{equation}
and 
\begin{equation}\label{eq:Jk-Fk-sym-direct}
	|\ST_\lambda(J_k\oplus \tau)|=|\ST_\lambda(F_k\oplus \tau)|.
\end{equation}
For $k=3$, Zhou and Yan obtained the following refinement
of~\eqref{eq:Jk-Fk}.

\begin{theorem}[{\cite[Theorem~1.9]{ZY}}]\label{thm:zy-epeak-sym}
		For any self-conjugate Young diagram $\lambda$, there exists
		a bijection between $\ST_\lambda(J_3)$ and $\ST_\lambda(F_3)$
		that preserves the exterior peak set.
	\end{theorem}

Let $\lambda$ be a
self-conjugate Young diagram and let $\tau$ be a permutation.
For $k\geq2$, consider the three sets
\[
\ST_\lambda(I_k\oplus\tau),\qquad
\ST_\lambda(J_k\oplus\tau),\qquad
\ST_\lambda(F_k\oplus\tau).
\]
For $k=3$, Yan, Wang and Zhou~\cite[Theorem~3.4]{YWZ} established
a peak set preserving bijection between the first two sets.
Using oscillating tableaux, Zhou and Yan obtained the following
generalization, confirming Conjecture~4.1 of~\cite{ZY}.

\begin{theorem}[{\cite[Theorem~1.6]{SetValued}}]\label{thm:zy-peak-sym}
		Let $k\geq1$. For any self-conjugate Young diagram $\lambda$
		and any permutation $\tau$, the peak set is equidistributed
		over $\ST_\lambda(I_k\oplus\tau)$ and
		$\ST_\lambda(J_k\oplus\tau)$.
	\end{theorem}

However, the exterior peak set may not be equidistributed
over $\ST_\lambda(I_k\oplus\tau)$ and
$\ST_\lambda(J_k\oplus\tau)$.
For $k=3$, combining
Proposition~\ref{prop:extension} with Theorem~\ref{thm:zy-epeak-sym},
Zhou and Yan obtained the following result.

\begin{theorem}[{\cite[Theorem~1.10]{ZY}}]\label{thm:zy-epeak-sum}
		For any permutation $\tau$ and any self-conjugate Young
		diagram $\lambda$, there exists a bijection between
		$\ST_\lambda(J_3\oplus\tau)$ and $\ST_\lambda(F_3\oplus\tau)$
		that preserves the exterior peak set.
	\end{theorem}

By employing Theorem~\ref{thm:zy-epeak-sum}, Zhou and Yan \cite{ZY}  established
Theorem~\ref{thm:zy-rai}. They further posed the following conjecture.

\begin{conjecture}[{\cite[Conjecture~4.2]{ZY}}]\label{conj:ZY}
		Let $k>3$. For any permutation $\tau$ and any self-conjugate
		Young diagram $\lambda$, there exists a bijection between
		$\ST_\lambda(J_k\oplus\tau)$ and $\ST_\lambda(F_k\oplus\tau)$
		that preserves the exterior peak set.
	\end{conjecture}

In this paper, we give a bijective proof of
Conjecture~\ref{conj:ZY}. We also establish the corresponding
result for transversals of any Young diagram. For this purpose we shall
use the following refinement of the result of Backelin, West
and Xin~\cite[Proposition~2.3]{BWX}.

\begin{proposition}\label{prop:extension-general}
		Let $\alpha$ and $\beta$ be permutations. Suppose that for every
		Young diagram $\mu$ there is a bijection between
		$\T_\mu(\alpha)$ and $\T_\mu(\beta)$ preserving the exterior
		peak set. Then for any permutation $\tau$ and any
		Young diagram $\lambda$, there is a bijection between
		$\T_\lambda(\alpha\oplus\tau)$ and $\T_\lambda(\beta\oplus\tau)$
		preserving the exterior peak set.
	\end{proposition}

In view of Propositions~\ref{prop:extension}
and~\ref{prop:extension-general}, it suffices to construct a
bijection between $\T_\lambda(J_k)$ and $\T_\lambda(F_k)$
which preserves the exterior peak set and commutes with taking
inverses. As pointed out by Zhou and Yan~\cite{ZY}, the bijection
$\phi^*$ of Backelin, West and Xin does not preserve the exterior
peak set in general.

In answer to  a problem posed by Bousquet-M\'elou and Steingr\'{\i}msson~\cite{BMS}, 
Bloom and Saracino~\cite{BS} provided  a reformulation of $\phi^*$
by modifying Fomin's construction of growth diagrams \cite{Fomin}.  
By providing a new modification of Fomin's construction of growth diagrams, we derive the following refinement of the result of Backelin, West
and Xin~\cite{BWX}.
\begingroup\spaceskip=.32em plus .16em minus .16em\relax
\begin{theorem}\label{thm:main}
		For $k\geq3$ and any  Young diagram $\lambda$,
		there exists a bijection
		$\Phi_{\lambda,k}\colon\T_\lambda(J_k)\longrightarrow
		\T_\lambda(F_k)$ such that for any $p\in\T_\lambda(J_k)$,
		we have
		\[
		\EP(p)=\EP(\Phi_{\lambda,k}(p)).
		\]
	\end{theorem}
\endgroup

It should be mentioned that  the equidistribution of the exterior peak set
in Theorem~\ref{thm:main} can also be deduced from a result of
Yan~\cite[Theorem~2.8]{YanAlt}.  
A further property of our bijection is that
$\Phi_{\lambda^T,k}(p^{-1})=(\Phi_{\lambda,k}(p))^{-1}$.
It follows that when $\lambda$ is self-conjugate, $p$ is
symmetric if and only if $\Phi_{\lambda,k}(p)$ is symmetric.
Thus the same bijection gives the following refinement
of~\eqref{eq:Jk-Fk}.

\begin{theorem}\label{thm:main-sym}
		For $k\geq3$ and any self-conjugate Young diagram $\lambda$, the map $\Phi_{\lambda,k}$
		induces  a bijection between 
		$\ST_\lambda(J_k)$ and  $
		\ST_\lambda(F_k)$ such that for any $p\in\ST_\lambda(J_k)$,
		we have
		\[
		\EP(p)=\EP(\Phi_{\lambda,k}(p)).
		\]
	\end{theorem}

Combining Proposition~\ref{prop:extension-general} with
Theorem~\ref{thm:main} and Proposition~\ref{prop:extension}
with Theorem~\ref{thm:main-sym}, we obtain the following
refinements of the second equality in
\eqref{eq:Jk-Fk-dirst} and of
\eqref{eq:Jk-Fk-sym-direct}, respectively.
 
  \begin{theorem}\label{thm:main-direct}
 	Let $k\geq3$. For any  Young diagram $\lambda$
 	and any permutation $\tau$, the exterior peak set is equidistributed
 	over $\T_\lambda(J_k\oplus\tau)$ and
 	$\T_\lambda(F_k\oplus\tau)$.
 \end{theorem}

 \begin{theorem}\label{thm:main-sym-direct}
 	Let $k\geq3$. For any self-conjugate Young diagram $\lambda$
 	and any permutation $\tau$, the exterior peak set is equidistributed
 	over $\ST_\lambda(J_k\oplus\tau)$ and
 	$\ST_\lambda(F_k\oplus\tau)$.
 \end{theorem}

We now return to reverse alternating permutations and involutions.
A permutation $\pi\in\S_{2m}$ is reverse alternating if and only if
$\EP(\pi)=\{1,3,\ldots,2m-1\}$. For $\pi\in\S_{2m+1}$ with
$m\geq1$, we need the same exterior peak set and the additional
condition $\pi_{2m}<\pi_{2m+1}$.  As an  application,  the bijection between 
$\T_\lambda(J_k\oplus\tau)$  and $\T_\lambda(F_k\oplus\tau)$ and the bijection between $\ST_\lambda(J_k\oplus\tau)$  and $\ST_\lambda(F_k\oplus\tau)$ enable us to 
present  an alternative bijective proof of Yan's result~\cite[(2.2)]{YanAlt}
for reverse alternating permutations and  derive a generalization of
Theorem~\ref{thm:zy-rai} for reverse alternating involutions.

\begin{corollary}\label{cor:reverse-alternating}
		Let $n\geq1$ and $k\geq3$. For any nonempty pattern $\tau$,
		we have
		\[
		\begin{aligned}
			|\mathcal{RA}_n(J_k\oplus\tau)|
			&=|\mathcal{RA}_n(F_k\oplus\tau)|,\\
			|\mathcal{RAI}_n(J_k\oplus\tau)|
			&=|\mathcal{RAI}_n(F_k\oplus\tau)|.
		\end{aligned}
		\]
	\end{corollary}

We remark that both equalities may fail when $\tau$ is empty.
For instance, let $n=k=3$. Then $J_3=321$ and $F_3=213$.
One can easily check that
\[
\begin{aligned}
	\mathcal{RA}_3(321)&=\{213,312\},&
	\mathcal{RA}_3(213)&=\{312\},\\
	\mathcal{RAI}_3(321)&=\{213\},&
	\mathcal{RAI}_3(213)&=\varnothing.
\end{aligned}
\]

The rest of the paper is organized as follows. In Section~\ref{sec:preliminaries}, by employing Fomin’s construction of growth diagrams, we establish a bijection $\phi$ between $\T_{\lambda}(J_k)$ and the set of oscillating tableaux in which each partition has at most $k-1$ rows. Relying on the bijection $\phi$, we can determine the exterior peak set of a transversal from the corresponding oscillating tableau. Moreover, we prove that  the map $\phi$ also induces a bijection between $\ST_{\lambda}(J_k)$ and the set of symmetric oscillating tableaux in which each partition has at most $k-1$ rows. In Section~\ref{sec:modified}, by introducing modified growth diagrams, we establish 
analogous results for transversals in $\T_\lambda(F_k)$ 
and then prove Theorems~\ref{thm:main} and~\ref{thm:main-sym}. Section~\ref{sec:extensions} is devoted to the proofs of Proposition~\ref{prop:extension-general} and Corollary~\ref{cor:reverse-alternating}.

	\section{Preliminaries}\label{sec:preliminaries}

	\subsection{Oscillating tableaux}\label{subsec:oscillating}
\begin{figure}[htbp]
		\centering
		\begin{tikzpicture}[x=1mm,y=1mm,yscale=-1]
			\def\yscale{3.1mm}
			\node[font=\small] at (0,0) {$t$};
			\foreach \stepno in {0,...,12}
			\node[font=\small] at (11+11.45*\stepno,0) {$\stepno$};
			\node at (0,10) {$O$};
			\Yempty{11,10}
			\Yat{22.45,10}{1}{1}{1}{}
			\Yat{33.9,10}{1}{2}{1,1}{}
			\Yat{45.35,10}{1}{1}{1}{}
			\Yat{56.8,10}{2}{1}{2}{\coldcell{2}{1}}
			\Yat{68.25,10}{3}{1}{3}{\coldcell{3}{1}}
			\Yat{79.7,10}{3}{2}{3,1}{\coldcell{1}{2}}
			\Yat{91.15,10}{3}{1}{3}{}
			\Yat{102.6,10}{2}{1}{2}{}
			\Yat{114.05,10}{1}{1}{1}{}
			\Yat{125.5,10}{1}{2}{1,1}{}
			\Yat{136.95,10}{1}{1}{1}{}
			\Yempty{148.4,10}
			\node at (0,24) {$U$};
			\Yempty{11,24}
			\Yat{22.45,24}{1}{1}{1}{}
			\Yat{33.9,24}{1}{2}{1,1}{}
			\Yat{45.35,24}{1}{1}{1}{}
			\Yat{56.8,24}{1}{2}{1,1}{\coldcell{1}{2}}
			\Yat{68.25,24}{2}{2}{2,1}{\coldcell{2}{1}}
			\Yat{79.7,24}{2}{3}{2,1,1}{\coldcell{1}{3}}
			\Yat{91.15,24}{1}{3}{1,1,1}{}
			\Yat{102.6,24}{2}{3}{2,1,1}{}
			\Yat{114.05,24}{1}{3}{1,1,1}{}
			\Yat{125.5,24}{1}{2}{1,1}{}
			\Yat{136.95,24}{1}{1}{1}{}
			\Yempty{148.4,24}
		\end{tikzpicture}
		\caption{Two oscillating tableaux of length $12$.}
		\label{fig:symosc}
	\end{figure}
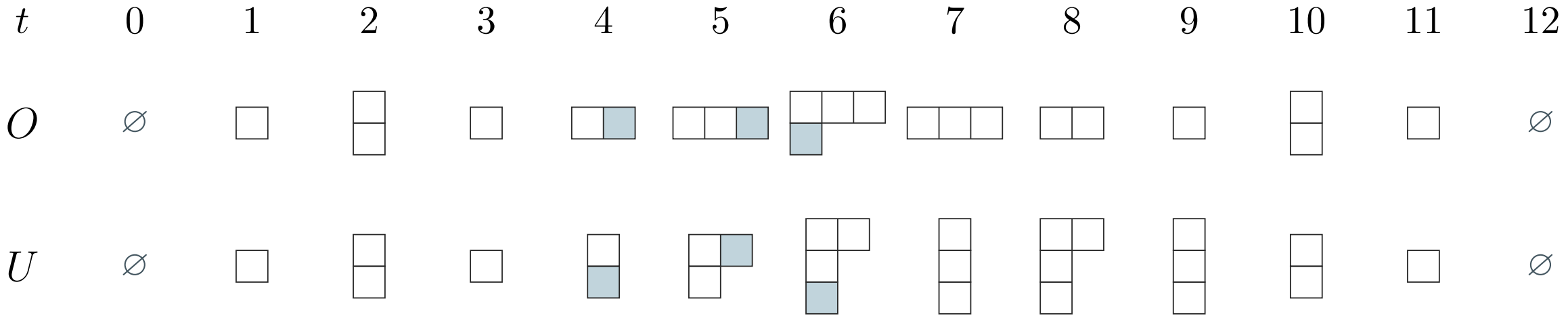

Oscillating tableaux first appeared in the work of
Berele~\cite{Berele}.
	Let $\varnothing$ denote the empty partition,
	with $|\varnothing|=0$.
	Following \cite{sundaram1990cauchy}, we call a
	sequence of integer partitions
	$O=(\varnothing=\mu^0,\mu^1,\ldots,\mu^n=\mu)$
	an \defterm{oscillating tableau} of shape $\mu$ and length $n$
	if, for all $1\leq t\leq n$, $\mu^t$ is obtained from
	$\mu^{t-1}$ by either adding or removing a square.
	In what follows, oscillating tableaux are always
	of shape $\varnothing$, unless otherwise specified.
For a sequence of integer partitions $O = (\mu^0, \mu^1, \dots, \mu^n)$, define $O^r = (\mu^n, \dots, \mu^1, \mu^0)$.
We call $O^r$ the \defterm{reverse} of $O$. Given an oscillating tableau $O$, $O^r$ is still an oscillating tableau.
If $O^r = O$, we say that $O$ is  \defterm{symmetric}. The oscillating tableau $O$ in Fig.~\ref{fig:symosc}
is symmetric, whereas the  oscillating tableau   $U$ is not symmetric.
	
	Given an oscillating tableau $O = (\mu^0, \mu^1, \dots, \mu^n)$, we can associate it with a sequence $w_1w_2\ldots w_n$ of $R$'s and $D$'s obtained from $O$ by reading $O$ forward and  letting $w_t=R$ (resp., $w_t=D$) whenever $\mu^t$ is obtained from $\mu^{t-1}$ by adding (resp., deleting) a square. Such a sequence is called the   \defterm{type} of $O$, denoted by $\type(O)$.

	 Given an   oscillating tableau $O = (\mu^0, \mu^1, \dots, \mu^n)$ with $\type(O)=w_1w_2\ldots w_n$, 
	for each $t$ with $w_t=R$, let $a_t$ denote the row
	index of the square added to $\mu^{t-1}$ to yield 
	$\mu^t$, where the rows are numbered from top to bottom.
	Following Zhou and Yan~\cite[Section~3.2]{SetValued}, we say
	that an index $t$ with $1<t<n$ is a \defterm{valley} of $O$
	if $w_{t-1}=w_t=w_{t+1}=R$ and $a_{t-1}\geq a_t<a_{t+1}$.
	Let $\Val(O)$ denote the set of valleys of $O$.
	
	For the two oscillating tableaux in Fig.~\ref{fig:symosc},
	we have $\type(O)=RRDRRRDDDRDD$ and $\type(U)=RRDRRRDRDDDD$.
	In both cases, the only three consecutive $R$'s occur
	in positions $4,5$ and $6$.
	As indicated by the shaded squares, $(a_4,a_5,a_6)=(1,1,2)$
	for $O$ and $(a_4,a_5,a_6)=(2,1,3)$ for $U$.
	Hence $\Val(O)=\Val(U)=\{5\}$.	

	\subsection{Partial permutations}

    Given a Young diagram $\mu$,  a {\em standard
	Young tableau} (SYT) $T$ of   shape $\mu$ is a filling of the  squares of the Young diagram $\mu$ with distinct numbers  such that the entries increase from left to right  along each row and from top to bottom along each
	column.

	A partial permutation $\pi$ is a bijection between two finite sets $I$ and $J$ of positive integers. We represent $\pi$ in two-line notation as
	\[
	\pi =
	\begin{pmatrix}
		i_1 & i_2 & \cdots & i_m \\
		j_1 & j_2 & \cdots & j_m
	\end{pmatrix},
	\]
	where $i_1 < \cdots < i_m$ and the $j_\ell$'s are distinct.  We say that $\pi$ {\em avoids} the pattern $\sigma$ if  $j_1j_2\ldots j_m$ avoids the pattern $\sigma$. 
	 
	 The Robinson--Schensted--Knuth map (RSK)~\cite{Stanley}   maps $\pi$ to a pair $(P_{\pi}, Q_{\pi})$ of standard Young tableaux of the same shape. We write this correspondence as $\pi \xrightarrow{\mathrm{RSK}} (P_{\pi},Q_{\pi})$.

	For example, if
	\[
	\pi=
	\begin{pmatrix}
		1 & 2 &5& 7 & 8 \\
		4 & 3 & 6& 1 & 2
	\end{pmatrix},
	\]
	 then
	 \[
	 P_\pi =
	 \begin{ytableau}
	 	1 & 2 \\
	 	3 & 6 \\
	 	4
	 \end{ytableau}\,, 
	 \qquad
	 Q_\pi =
	 \begin{ytableau}
	 	1 & 5 \\
	 	2 & 8\\
	 	7
	 \end{ytableau}\,.
	 \]

	 Schensted~\cite[Theorems~1 and~2]{Schensted} showed that
	 the length of the longest increasing (resp.\ decreasing)
	 subsequence of $\pi$ equals the number of columns
	 (resp.\ rows) of $P_\pi$.
	 \begin{lemma}\label{lem:RSK}
	 	Fix $k\geq 1$. 
	 	Given a partial permutation $\pi$,  let $\pi \xrightarrow{\mathrm{RSK}} (P_{\pi},Q_{\pi})$.  Then $\pi$ avoids $J_k$ if and only if   $P_{\pi}$ has at most $k-1$ rows.
	 	\end{lemma}
	
	\subsection{Growth diagrams}\label{subsec:growth}
	
	Let $\lambda$ be a Young diagram with $n$ rows and
	$n$ columns, and let $p=p_1p_2\cdots p_n$ be a
	transversal of shape $\lambda$.
	In what follows, we use Fomin's growth diagram construction~\cite{fomin1986generalized,Fomin}
	to associate to $p$ an oscillating tableau $\phi(p)$ of length $2n$; see also  Krattenthaler \cite{Kra}.
	
\begin{figure}[htb]
		\centering
		\begin{tikzpicture}[
			x=8mm,y=8mm,
			part/.style={font=\scriptsize,anchor=north east,
				inner xsep=1.2pt,inner ysep=1.8pt},
			index/.style={font=\scriptsize,text=black!75},
			stepedge/.style={line width=.75pt,
				-{Stealth[length=1.55mm,width=1.25mm]}}]
			\foreach \panel/\offset in {0/0,1/8.4}{
				\begin{scope}[shift={(\offset,0)}]
					\fill[black!13] (5,3) rectangle (6,4);
					\foreach \j/\len in {1/6,2/6,3/6,4/6,5/5,6/2}{
						\draw[black!55,line width=.35pt] (0,\j)--(\len,\j);
						\node[index] at (-.68,\j-.5) {$\j$};
					}
					\foreach \i/\htcol in {1/6,2/6,3/5,4/5,5/5,6/4}{
						\draw[black!55,line width=.35pt] (\i,0)--(\i,\htcol);
						\node[index] at (\i-.5,-.68) {$\i$};
					}
					\draw[line width=.65pt] (0,6)--(0,0)--(6,0);
					\draw[line width=.75pt]
					(0,6)--(2,6)--(2,5)--(5,5)--(5,4)--(6,4)--(6,0);
					\foreach \j [count=\i] in {6,3,2,5,1,4}
					\fill (\i-.5,\j-.5) circle[radius=2pt];
					\node[part] at (0,0) {$\varnothing$};
					\foreach \i in {1,...,6}{
						\node[part] at (\i,0) {$\varnothing$};
						\node[part] at (0,\i) {$\varnothing$};
					}
					\ifnum\panel=1
					\foreach \i/\htcol in {1/6,2/6,3/5,4/5,5/5,6/4}
					\draw[stepedge] (\i-1,\htcol)--(\i-.64,\htcol);
					\foreach \j/\len in {1/6,2/6,3/6,4/6,5/5,6/2}
					\draw[stepedge] (\len,\j)--(\len,\j-.60);
					\foreach \y/\rowlist in {
						6/{1,11},
						5/{0,1,11,21,211},
						4/{0,1,11,11,111,211},
						3/{0,1,11,11,111,111},
						2/{0,0,1,1,11,11},
						1/{0,0,0,0,1,1}}{
						\foreach \v [count=\x] in \rowlist
						\node[part] at (\x,\y)
						{$\ifnum\v=0 \varnothing\else\v\fi$};
					}
					\node[font=\small] at (3,-1.32) {(b) $\G(p)$};
					\else
					\node[font=\small] at (3,-1.32) {(a) $p=632514$};
					\fi
				\end{scope}
			}
		\end{tikzpicture}
		\caption{The initial labeling and the growth diagram of $p=632514$.}
		\label{fig:growth}
	\end{figure}
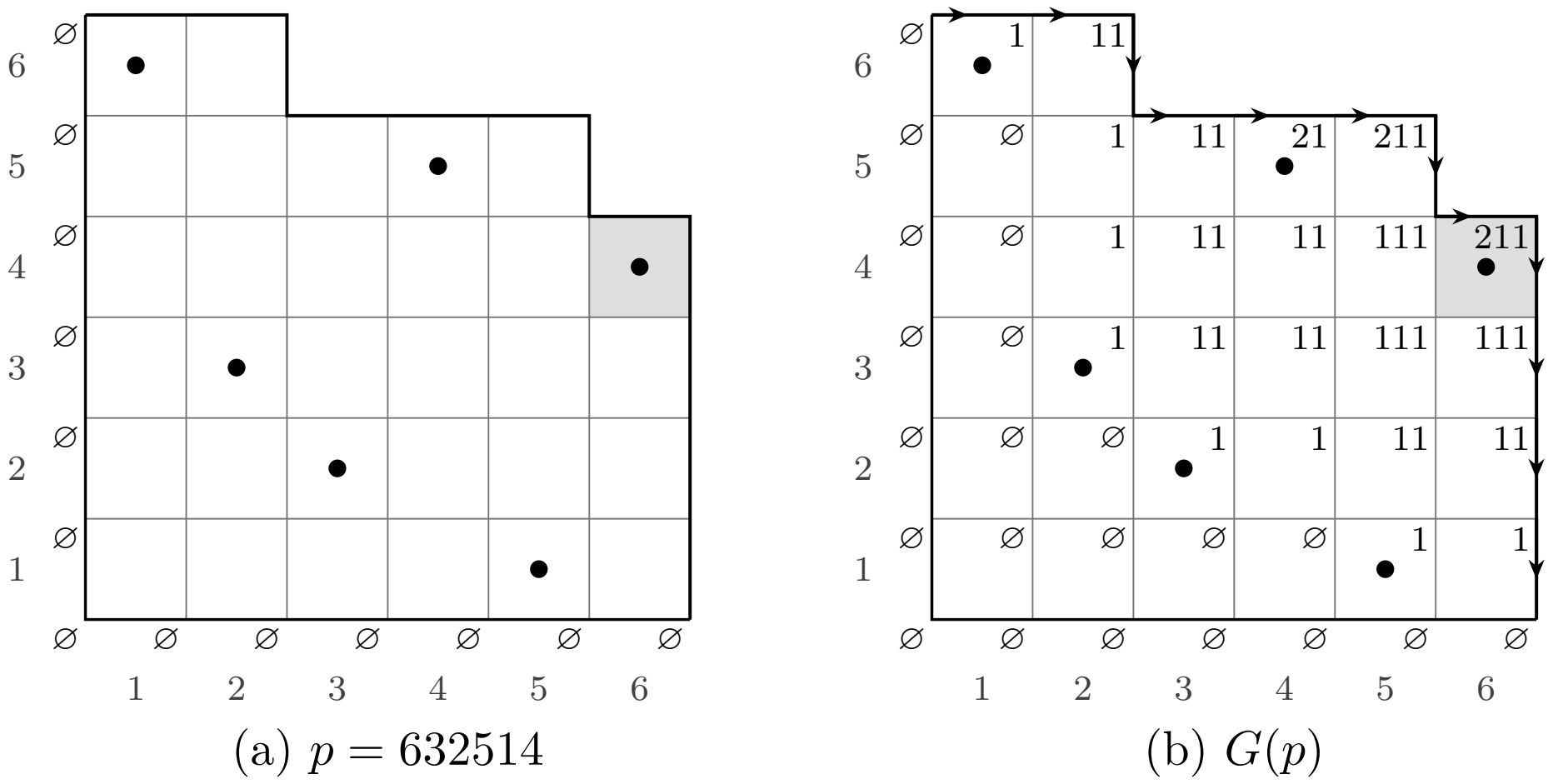

	Label the corners of the squares of $\lambda$ with
	partitions. We begin by assigning the empty partition
	$\varnothing$ to all the corners along the left and
	bottom sides of $\lambda$. For example, consider the transversal
	$p=632514$ of shape $\lambda=666652$.   The initial labeling
	of $p$ is shown in Fig.~\figpartref{fig:growth}{a}.
	
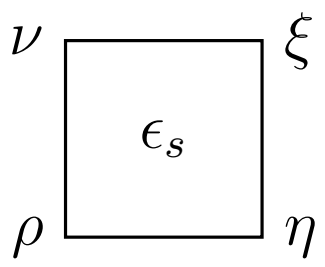
\begin{figure}[htbp]
	\centering
	\begin{tikzpicture}[x=13mm,y=13mm]
		\draw[line width=.6pt] (0,0) rectangle (1,1);
		\node[left]  at (0,0) {$\rho$};
		\node[left]  at (0,1) {$\nu$};
		\node[right] at (1,0) {$\eta$};
		\node[right] at (1,1) {$\xi$};
		\node at (.5,.5) {$\epsilon_s$};
	\end{tikzpicture}
	\caption{  The labeling of the corners of the square $s$.}
	\label{fig:cell}
	\end{figure}

	For a square $s$, let $\epsilon_s$ denote the entry in $s$.
	Let $\rho,\nu,\eta,\xi$ denote the labels at its lower left,
	upper left, lower right and upper right corners, respectively,
	as shown in Fig.~\ref{fig:cell}.
	We determine $\xi$ by the following   \defterm{local forward rules}.

	\begin{enumerate}[label=\textup{(F\arabic*)},
		leftmargin=*,itemsep=2pt]
		\item\label{rule:F1}If $\epsilon_s=0$ and
		$\rho=\nu=\eta$, then $\xi=\rho$.
		
	\item\label{rule:F2} If $\epsilon_s=1$, then
	$\rho=\nu=\eta$. We obtain $\xi$ from $\rho$ by adding a square
	to the first row.

		\item\label{rule:F3} If $\epsilon_s=0$ and
		$\rho\subsetneq \nu=\eta$, then $\nu$ is obtained from $\rho$
		by adding a square to some row $r$. We obtain $\xi$
		from $\nu$ by adding a square to row $r+1$.
		
			\item\label{rule:F4} If $\epsilon_s=0$ and
		$\nu\ne \eta$, then $\xi=\nu\cup \eta$,  the partition whose $i$th entry is the maximum of the $i$th entries of $\nu$ and $\eta$.
		(Here we regard the absence of an entry as the presence of an entry $0$.)
	\end{enumerate}
	
	Beginning with the bottom row, we apply these
	rules from left to right in each row.
	The resulting array is called the
	\defterm{growth diagram} $\G(p)$ of $p$.
	
 	Read the labels of the corners along the right/up border
 of the Young diagram $\lambda$, as indicated by the
 arrows in Fig.~\figpartref{fig:growth}{b}.
 Denote the resulting sequence of partitions by
 \[
 \phi(p)=(\varnothing=\mu^0,\mu^1,\ldots,
 \mu^{2n}=\varnothing).
 \]

	Fig.~\figpartref{fig:growth}{b} shows the growth diagram $\G(p)$.
	Each label is written just below and to the left of the
	corresponding corner. For the shaded square $s=(6,4)$,
	we have $\epsilon_s=1$ and $\rho=\nu=\eta=111$.
	By rule~\ref{rule:F2}, we add a square to the first row of $111$
	to obtain $\xi=211$.  Reading the labels of the corners along the right/up border
	of the Young diagram $\lambda$, we get 
	$$
	\phi(p)=(\varnothing, 1, 11, 1,11,21,211,111,211,111,11,1,\varnothing).
	$$
	
	Conversely, 
	if we are given $\lambda$ and the partitions in the growth diagram for $p$  that occur along
	the right/up border of $\lambda$, we can inductively reconstruct the rest of the growth diagram and the  transversal $p$ as follows. 
	For a  square $s$, let $\rho,\nu,\eta,\xi$ denote the labels
	at its lower left, upper left, lower right and upper right corners  as shown in Fig.~\ref{fig:cell}. 
	We determine $\rho$  and $\epsilon_s$ by the following  \defterm{local  backward rules}.

	\begin{enumerate}[label=\textup{(L\arabic*)},
		leftmargin=*,itemsep=2pt]
		\item[(B1)] If 
		$\xi=\nu=\eta$, then  $\epsilon_s=0$ and $ \rho=\xi$.

		\item[(B2)] If 
		$\nu=\eta$ and $\xi$  is obtained from $\nu$ by adding a square
		to the first row, then let $\epsilon_s=1$ and $\rho=\nu=\eta$.
		
			\item[(B3)]If 
		$  \nu=\eta$ and $\xi$ is obtained from $\nu$
		by adding a square to some row $r+1$ for some $r\geq 1$, then let $\epsilon_s=0$ and  let $\rho$ be  obtained from  $\nu$
		by removing a square from row $r$.
		
		\item[(B4)] If  
		$\nu\ne \eta$,  then let $\epsilon_s=0$ and  let $\rho =\nu \cap \eta$, the partition whose $i$th entry is the minimum of the $i$th entries of $\nu$ and $\eta$. 
	\end{enumerate}

	Following Krattenthaler \cite{Kra}, 
	given a  Young diagram  $\lambda$, let
	$w(\lambda)$ denote the sequence obtained by writing
	$R$ (resp.,  $D$) for each right step (resp.,  down step)
   along the right/up border of the  Young diagram 
	$\lambda$.  
	Let $\OO_\lambda$ denote the set of oscillating
	tableaux $U$ such that $\type(U)=w(\lambda)$.
	For $k\geq1$, let $\OO_{\lambda,k}$ denote the set
	of oscillating tableaux in $\OO_\lambda$ in which
	each partition has at most $k$ rows.
	Let $\SO_\lambda$ and
	$\SO_{\lambda,k}$ denote the sets of
	symmetric oscillating tableaux in $\OO_\lambda$ and
	$\OO_{\lambda,k}$, respectively.

 Given a Young diagram $\lambda$ and a square $(i,j)$ in  $\lambda$, 
 let $R(i,j)$ denote the rectangle 
   consisting of all squares $(i',j')$ such that $i'\leq i$
   and $j'\leq j$.

\begin{lemma}[{See \cite[Lemma~2.1]{BS} or
		\cite[Theorem~7.13.5]{Stanley}}]\label{lem:growth-bs}
	For any square $(i,j)$, the partition assigned to the upper right
	corner of $(i,j)$ is the shape of the  insertion tableau (or recording tableau) for the partial permutation  resulting
	from the restriction of $p$ to the rectangle  $R(i,j)$.
\end{lemma}

	\begin{lemma}[{\cite[Theorems~1 and~2]{Kra}}]\label{lem:growth}
		The map $\phi$ is a bijection between $\T_\lambda$
		and $\OO_\lambda$. Moreover, for any $p\in\T_\lambda$
		and any integer $k\geq2$, we have
		\[
		p\in\T_\lambda(J_k)\quad\Longleftrightarrow\quad
		\phi(p)\in\OO_{\lambda,k-1}.
		\]
	\end{lemma}

	Given $p\in\T_\lambda$ and $(d,j)\in\lambda$, suppose that
	the $1$'s in the rectangle $R(d,j)$ occur at positions
	$(c_1,r_1),(c_2,r_2),\ldots,(c_m,r_m)$ with
	$c_1<c_2<\cdots<c_m$.
	For each $1\leq\ell\leq m$, let $b_\ell$ denote the row
	index of the square added to the partition at the upper
	left corner of $(c_\ell,j)$ to obtain the partition at
	its upper right corner in $\G(p)$.
	Combining Lemma~\ref{lem:growth-bs} and the property of the 
	Robinson--Schensted--Knuth correspondence 
	(see~\cite[Lemma~7.23.1]{Stanley}), we deduce that
	for all $1\leq\ell<m$,
	\begin{equation}\label{eq:rectangle-rows}
		r_\ell>r_{\ell+1}
		\quad\Longleftrightarrow\quad
		b_\ell<b_{\ell+1}.
	\end{equation}
	Since three consecutive $R$'s in $w(\lambda)$ correspond
	to three consecutive columns of the same length, we obtain
	the following result by applying~\eqref{eq:rectangle-rows}
	to the two adjacent pairs of these columns.

	\begin{lemma}\label{lem:rectangle-rows}
		Let $\lambda$ be a Young diagram with $n$ rows and
		$n$ columns and let $w(\lambda)=w_1w_2\cdots w_{2n}$.
		Let $p=p_1p_2\cdots p_n\in\T_\lambda$ and
		$\phi(p)=(\mu^0,\mu^1,\ldots,\mu^{2n})$.
		Suppose that the $i$-th $R$ in $w(\lambda)$ occurs
		in position~$t$ and that $w_{t-1}=w_t=w_{t+1}=R$.
		Let $a_{t-1},a_t$ and $a_{t+1}$ denote the row indices
		of the squares added to $\mu^{t-2},\mu^{t-1}$ and
		$\mu^t$ to yield  $\mu^{t-1},\mu^t$ and $\mu^{t+1}$,
		respectively. Then we have
		\[
		p_{i-1}<p_i>p_{i+1}
		\quad\Longleftrightarrow\quad
		a_{t-1}\geq a_t<a_{t+1}.
		\]
	\end{lemma}

		\begin{lemma}\label{lem:growth-epeak}
		Let $k\geq2$ and let $\lambda$ be a  
		Young diagram with $n$ rows and $n$ columns.
		For any $p=p_1\cdots p_n\in\T_\lambda(J_k)$, let
		$\phi(p)=(\mu^0,\mu^1,\ldots,\mu^{2n})$.
		If the $i$-th $R$ in $w(\lambda)$ occurs in
		position~$t$, then
		\[
		i\in\Peak(p)\quad\Longleftrightarrow\quad t\in\Val(\phi(p)).
		\]
		Moreover, if $n\geq2$, then $1\in\EP(p)$ if and
		only if $\mu^2=11$.
	\end{lemma}
	
	\begin{proof}
		Write $w(\lambda)=w_1w_2\cdots w_{2n}$.
		If $i=1$ or $i=n$, then $i\notin\Peak(p)$ and
		$t\notin\Val(\phi(p))$. For $1<i<n$, columns
		$i-1,i,i+1$ have the same length if and only if
		$w_{t-1}=w_t=w_{t+1}=R$. Hence the first assertion
		follows from Lemma~\ref{lem:rectangle-rows}
		and the definitions of peaks and valleys.
		
		Finally, suppose that $n\geq2$. If the first two columns
		have different lengths, then $1\notin\EP(p)$ and
		$\mu^2=\varnothing$. Otherwise, both columns have
		length $n$. Applying~\eqref{eq:rectangle-rows} to
		the rectangle $R(2,n)$, we deduce that $p_1>p_2$
		if and only if $a_1<a_2$. Since $\mu^1=1$,
		this is equivalent to $\mu^2=11$.
		This completes the proof.
	\end{proof}
	
	The following result is an immediate consequence of Lemmas \ref{lem:growth} and \ref{lem:growth-epeak}.
		\begin{theorem}\label{thm:growth-epeak}
		Let $k\geq2$ and let $\lambda$ be a 
		Young diagram with $n$ rows and  $n$ columns.
		The map $\phi$ induces a bijection between
		$\T_\lambda(J_k)$ and $\OO_{\lambda,k-1}$.
		For any $p=p_1\cdots p_n\in\T_\lambda(J_k)$, let
		$U=\phi(p)=(\mu^0,\mu^1,\ldots,\mu^{2n})$.
		If the $i$-th $R$ in $w(\lambda)$ occurs in
		position~$t$, then
		\[
		i\in\Peak(p)\quad\Longleftrightarrow\quad t\in\Val(U).
		\]
		Moreover, if $n\geq2$, then $1\in\EP(p)$ if and
		only if $\mu^2=11$.
	\end{theorem}

	For example, reading the labels along the right/up border
	of $\lambda$ in Fig.~\figpartref{fig:growth}{b}, we obtain
	$\phi(p)=U$, where $U$ is the oscillating tableau in the
	second row of Fig.~\ref{fig:symosc}.
	Since $U\in\OO_{\lambda,3}$, we have $p\in\T_\lambda(J_4)$.
	The fourth $R$ in $w(\lambda)=RRDRRRDRDDDD$ occurs in
	position~$5$. Since $\Val(U)=\{5\}$ and $\mu^2=11$,
	it follows from Theorem~\ref{thm:growth-epeak} that
	$\Peak(p)=\{4\}$ and $\EP(p)=\{1,4\}$.

	Given a Young diagram $\lambda$, one can easily check that
	$p\in\T_\lambda$ if and only if $p^{-1}\in\T_{\lambda^T}$.
	Following Stanley~\cite[p.~330]{Stanley}, 
	if we transpose the growth diagram $G(p)$ (i.e., reflect
	about the main diagonal of $\lambda$), then the symmetry of the
	local rules \ref{rule:F1}--\ref{rule:F4} with respect to transposition shows
	that we get simply the growth diagram $G(p^{-1})$.
	Hence $\phi(p^{-1})=(\phi(p))^r$.
	Combining this with Theorem~\ref{thm:growth-epeak}, we
	obtain the following property of the map $\phi$.
	
	\begin{theorem}\label{thm:growth-epeak-sym}
	Let $k\geq2$ and let $\lambda$ be a self-conjugate
	Young diagram with $n$ columns.
	The map $\phi$ induces a bijection between
	$\ST_\lambda(J_k)$ and $\SO_{\lambda,k-1}$.
	For any $p=p_1\cdots p_n\in\ST_\lambda(J_k)$, let
	$U=\phi(p)=(\mu^0,\mu^1,\ldots,\mu^{2n})$.
	If the $i$-th $R$ in $w(\lambda)$ occurs in
	position~$t$, then
	\[
	i\in\Peak(p)\quad\Longleftrightarrow\quad t\in\Val(U).
	\]
	Moreover, if $n\geq2$, then $1\in\EP(p)$ if and
	only if $\mu^2=11$.
\end{theorem}

 For example, Fig.~\figpartref{fig:symmetric-growth}{a}
 shows the growth diagram
 $\G(p)$ of the symmetric transversal $p=5736142$ of shape
 $\lambda=7777765$. Reading the labels along the right/up
 border of $\lambda$ in either direction, we obtain the
 same sequence of partitions. Thus $\phi(p)$ is symmetric.

	\section{Modified growth diagrams}\label{sec:modified}
	
	To prove Theorems~\ref{thm:main} and~\ref{thm:main-sym},
	we shall establish analogues of
	Theorems~\ref{thm:growth-epeak}
	and~\ref{thm:growth-epeak-sym} for $F_k$.
	Throughout this section,  we assume that  $k\geq3$.
	
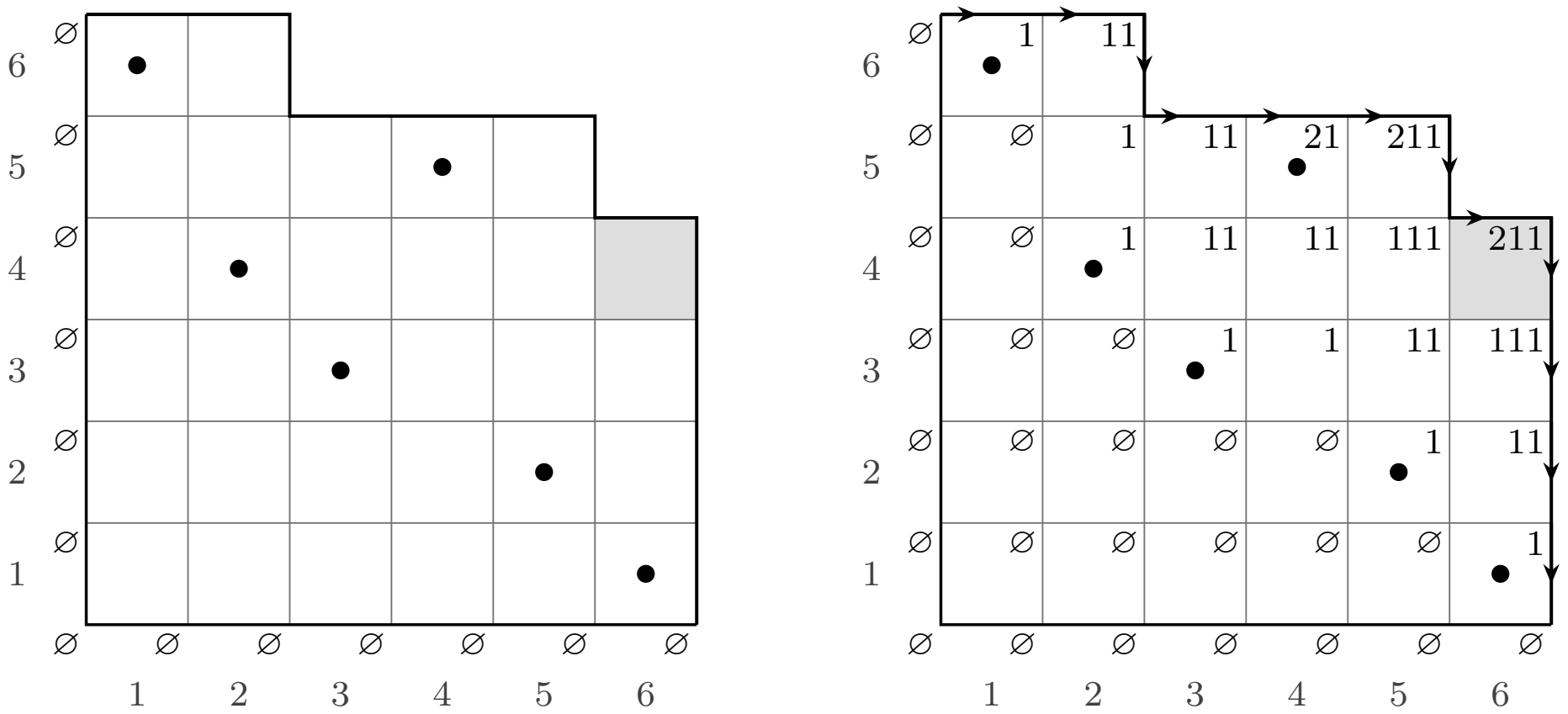
\begin{figure}[htb]
		\centering
		\begin{tikzpicture}[
			x=8mm,y=8mm,
			part/.style={font=\scriptsize,anchor=north east,
				inner xsep=1.2pt,inner ysep=1.8pt},
			index/.style={font=\scriptsize,text=black!75},
			stepedge/.style={line width=.75pt,
				-{Stealth[length=1.55mm,width=1.25mm]}}]
			\foreach \panel/\offset in {0/0,1/8.4}{
				\begin{scope}[shift={(\offset,0)}]
					\fill[black!13] (5,3) rectangle (6,4);
					\foreach \j/\len in {1/6,2/6,3/6,4/6,5/5,6/2}{
						\draw[black!55,line width=.35pt] (0,\j)--(\len,\j);
						\node[index] at (-.68,\j-.5) {$\j$};
					}
					\foreach \i/\htcol in {1/6,2/6,3/5,4/5,5/5,6/4}{
						\draw[black!55,line width=.35pt] (\i,0)--(\i,\htcol);
						\node[index] at (\i-.5,-.68) {$\i$};
					}
					\draw[line width=.65pt] (0,6)--(0,0)--(6,0);
					\draw[line width=.75pt]
					(0,6)--(2,6)--(2,5)--(5,5)--(5,4)--(6,4)--(6,0);
					\foreach \j [count=\i] in {6,4,3,5,2,1}
					\fill (\i-.5,\j-.5) circle[radius=2pt];
					\node[part] at (0,0) {$\varnothing$};
					\foreach \i in {1,...,6}{
						\node[part] at (\i,0) {$\varnothing$};
						\node[part] at (0,\i) {$\varnothing$};
					}
					\ifnum\panel=1
					\foreach \i/\htcol in {1/6,2/6,3/5,4/5,5/5,6/4}
					\draw[stepedge] (\i-1,\htcol)--(\i-.64,\htcol);
					\foreach \j/\len in {1/6,2/6,3/6,4/6,5/5,6/2}
					\draw[stepedge] (\len,\j)--(\len,\j-.60);
					\foreach \y/\rowlist in {
						6/{1,11},
						5/{0,1,11,21,211},
						4/{0,1,11,11,111,211},
						3/{0,0,1,1,11,111},
						2/{0,0,0,0,1,11},
						1/{0,0,0,0,0,1}}{
						\foreach \v [count=\x] in \rowlist
						\node[part] at (\x,\y)
						{$\ifnum\v=0 \varnothing\else\v\fi$};
					}
					\node[font=\small] at (3,-1.32) {(b) $\G_4(q)$};
					\else
					\node[font=\small] at (3,-1.32) {(a) $q=643521$};
					\fi
				\end{scope}
			}
		\end{tikzpicture}
		\caption{The initial labeling and the modified growth diagram
			of $q=643521$ for $k=4$.}
		\label{fig:modified-growth}
	\end{figure}

	Let $\lambda$ be a Young diagram with $n$ rows and
	$n$ columns, and let $q=q_1q_2\cdots q_n$ be a
	transversal of  shape  $\lambda$. 
	As in Section~\ref{subsec:growth}, we begin by assigning
	the empty partition $\varnothing$ to all the corners along
	the left and bottom borders of $\lambda$. For the transversal
	$q=643521$ of shape  $\lambda=666652$,
	the initial labels are shown in Fig.~\figpartref{fig:modified-growth}{a}.
	
	For a square $s$, we use the notation illustrated in  Fig.~\ref{fig:cell}.   
	We  shall modify rules \ref{rule:F2} and \ref{rule:F3} by interchanging the roles
	of rows and columns when $\nu=\eta$ and $\nu$ has at
	least $k-1$ rows. In this case, $\xi$ has one more row
	than $\nu$ if and only if $s$ contains a $1$.
	We determine $\xi$ by the following
	\defterm{modified local forward rules}.
	
	\begin{enumerate}[label=\textup{(F$\arabic*'$)},
		leftmargin=*,itemsep=2pt]
		\item[(F1)] If $\epsilon_s=0$ and $\rho=\nu=\eta$,
		then $\xi=\rho$.
		
		\setcounter{enumi}{1}
		\item\label{rule:L4prime} If $\epsilon_s=1$, then
		$\rho=\nu=\eta$. We obtain $\xi$ from $\rho$ by
		adding a square
		\begin{enumerate}[label=\textup{(\roman*)},
			ref=\theenumi\textup{(\roman*)},leftmargin=*,nosep]
			\item\label{rule:L4prime-row}
			to the first row if $\rho$ has fewer than $k-1$ rows, or
			\item\label{rule:L4prime-col}
			to the first column if $\rho$ has at least $k-1$ rows.
		\end{enumerate}
		
		\item\label{rule:L2prime} If $\epsilon_s=0$ and
		$\rho\subsetneq\nu=\eta$, then $\nu$ is obtained
		from $\rho$ by adding a square in row $r$ and
		column $c$. We obtain $\xi$ from $\nu$ by adding
		a square
		\begin{enumerate}[label=\textup{(\roman*)},
			ref=\theenumi\textup{(\roman*)},leftmargin=*,nosep]
			\item\label{rule:L2prime-row}
			to row $r+1$ if $\nu$ has fewer than $k-1$ rows, or
			\item\label{rule:L2prime-col}
			to column $c+1$ if $\nu$ has at least $k-1$ rows.
		\end{enumerate}
		
		\renewcommand{\theenumi}{\textup{(F\arabic{enumi})}}
        \renewcommand{\labelenumi}{\theenumi}
        \item\label{F4} If $\epsilon_s=0$ and $\nu\ne\eta$,
		then $\xi=\nu\cup\eta$.
	\end{enumerate}
	
	Beginning with the bottom row, we apply these
	rules from left to right in each row.
	The resulting array is called the
	\defterm{modified growth diagram} $\G_k(q)$ of $q$.

		Read the labels of the corners along the right/up border
	of the Young diagram $\lambda$, as indicated by the
	arrows in Fig.~\figpartref{fig:modified-growth}{b}. Denote the
	resulting sequence of partitions by
	\[
	\phi_k(q)=(\varnothing=\mu^0,\mu^1,\ldots,
	\mu^{2n}=\varnothing).
	\]
	
	Fig.~\figpartref{fig:modified-growth}{b} illustrates the
	modified growth diagram of $q=643521$ for $k=4$.
	For the shaded square $(6,4)$, we have $\rho=11$ and
	$\nu=\eta=111$. Here $\nu$ has $k-1=3$ rows and  $\nu$ is obtained from $\rho$ by adding a square to the first column. By rule~\ref{rule:L2prime-col}, we add a square
	to the second column of $111$ to obtain $\xi=211$.
		Reading the labels of the corners along the right/up border
	of the Young diagram $\lambda$, we get
	$$
	\phi_4(q)=(\varnothing, 1,11,1,11,21,211,111,211,111,11,1,\varnothing).
	$$

		Conversely, given $\lambda$ and $\phi_k(q)$, we can
		inductively reconstruct the remaining labels and the
		transversal $q$. For each square $s$ as shown in Fig.~\ref{fig:cell}, we determine
		$\rho$ and $\epsilon_s$ from $\nu,\eta$ and $\xi$ by
		the following \defterm{modified local backward rules}.
		
		\begin{enumerate}[label=\textup{(B$\arabic*'$)},
			leftmargin=*,itemsep=2pt]
			\item[(B1)] If $\xi=\nu=\eta$, then $\epsilon_s=0$
			and $\rho=\xi$.
			
			\setcounter{enumi}{1}
			\item\label{rule:B2prime} Suppose that $\nu=\eta\subsetneq \xi$.
			\begin{enumerate}[label=\textup{(\roman*)},
				ref=\theenumi\textup{(\roman*)},leftmargin=*,nosep]
				\item\label{rule:B2prime-row}
				If $\nu$ has fewer than $k-1$ rows and $\xi$ is
				obtained from $\nu$ by adding a square to the
				first row, then $\epsilon_s=1$ and $\rho=\nu=\eta$.
				
				\item\label{rule:B2prime-col}
				If $\nu$ has at least $k-1$ rows and $\xi$ is
				obtained from $\nu$ by adding a square to the
				first column, then $\epsilon_s=1$ and $\rho=\nu=\eta$.
			\end{enumerate}
			
			\item\label{rule:B3prime} Suppose that $\nu=\eta\subsetneq \xi$.
			\begin{enumerate}[label=\textup{(\roman*)},
				ref=\theenumi\textup{(\roman*)},leftmargin=*,nosep]
				\item\label{rule:B3prime-row}
				If $\nu$ has fewer than $k-1$ rows and $\xi$ is
				obtained from $\nu$ by adding a square to row
				$r+1$ for some $r\geq1$, then $\epsilon_s=0$
				and $\rho$ is obtained from $\nu$ by removing
				a square from row $r$.
				
				\item\label{rule:B3prime-col}
				If $\nu$ has at least $k-1$ rows and $\xi$ is
				obtained from $\nu$ by adding a square to column
				$c+1$ for some $c\geq1$, then $\epsilon_s=0$
				and $\rho$ is obtained from $\nu$ by removing
				a square from column $c$.
			\end{enumerate}
			
			\item[(B4)] If $\nu\ne\eta$, then $\epsilon_s=0$
			and $\rho=\nu\cap\eta$.
		\end{enumerate}
		Comparing the labels of the corners along the right/up
		border of the Young diagram $\lambda$ in Figs.~\figpartref{fig:growth}{b}
		and~\figpartref{fig:modified-growth}{b}, we see that
		$\phi(p)=\phi_4(q)$, where $p=632514$.
		Note that $q$ avoids $F_4=3214$ and $\phi_4(q)\in\OO_{\lambda,3}$.
	
\begin{lemma}\label{lem:J_k}
	For any square $(i,j)$, the partition assigned to the upper right
	corner of $(i,j)$ in the modified growth diagram $\G_k(q)$ of $q\in\T_{\lambda}$ has at most $k-2$ rows if and only if    the restriction of $q$ to the rectangle  $R(i,j)$ avoids $J_{k-1}$.
\end{lemma}

\begin{proof}
	By Lemmas~\ref{lem:RSK} and~\ref{lem:growth-bs}, the
	assertion holds for the ordinary growth diagram $\G(q)$.
	Thus it suffices to show that the partitions assigned
	to the upper right corner of $(i,j)$ in $\G(q)$ and
	$\G_k(q)$ coincide whenever either of them has at most
	$k-2$ rows.
	
	In both $\G(q)$ and $\G_k(q)$,  the numbers of rows of the partitions are weakly
	increasing   from left to right
	and from bottom to top. Hence, if the partition assigned
	to the upper right corner of $(i,j)$ in either diagram
	has at most $k-2$ rows, then so does every partition
	in $R(i,j)$. Since the two sets of local forward rules
	differ only when $\nu=\eta$ and $\nu$ has at least $k-1$
	rows, the labels in $R(i,j)$ satisfy both sets of local
	forward rules and hence are the same in the two diagrams.
	This completes the proof.
\end{proof}

The following is an analogue of Lemma~\ref{lem:growth}.
	
	\begin{lemma}\label{lem:modified-growth}
		The map $\phi_k$ is a bijection between $\T_\lambda$
		and $\OO_\lambda$. Moreover, for any $q\in\T_\lambda$,
		\[
		q\in\T_\lambda(F_k)\quad\Longleftrightarrow\quad
		\phi_k(q)\in\OO_{\lambda,k-1}.
		\]
	\end{lemma}
	
\begin{proof}
	Let $q\in\T_\lambda$. For each square $s=(i,j)$ in the
	modified growth diagram $\G_k(q)$, we use the notation
	of Fig.~\ref{fig:cell}. It follows from the modified
	local forward rules that $\nu,\eta\subseteq\xi$ and
	\begin{equation}\label{eq:local-size}
		|\xi|=|\nu|+|\eta|-|\rho|+\epsilon_s.
	\end{equation}
	By induction on $i+j$, one can easily verify the following fact.
	
	\noindent{\bf \hypertarget{fact:count}{Fact 1:}}  $|\xi|$ is the
	number of  $1$'s  in $R(i,j)$. 
	
	Since there is exactly one
	$1$ in each row and each column, each right step along
	the right/up border of $\lambda$ adds a square and each
	down step removes a square. Hence $\phi_k(q)\in\OO_\lambda$.
	
	By the modified local backward rules, $q$ is uniquely
	determined by $\phi_k(q)$. Thus $\phi_k$ is injective.
	Since $|\T_\lambda|=|\OO_\lambda|$ by
	Lemma~\ref{lem:growth}, we conclude that $\phi_k$ is a
	bijection.
	
	We proceed to prove the second assertion.
	Since $F_k=J_{k-1}\oplus1$, it follows from
	Lemma~\ref{lem:J_k} that $q$ contains $F_k$ if and only
	if there exists a square $s$ containing a $1$ such that
	the partition $\rho$ at its lower left corner in
	$\G_k(q)$ has at least $k-1$ rows.
	Suppose that $q$ contains $F_k$ and let $s$ be such a
	square. By rule~\ref{rule:L4prime-col}, $\xi$ has at
	least $k$ rows. Since every partition in $\G_k(q)$ is
	contained in a partition on the right/up border of
	$\lambda$, we have $\phi_k(q)\notin\OO_{\lambda,k-1}$.
	
	Conversely, suppose $\phi_k(q)\notin \OO_{\lambda,k-1}$.
	Among all squares  $(i,j)\in\lambda$ such that $\xi$ has at least $k$ rows, let $s$ be a square for which $i+j$ is minimal.
	By the minimality of $i+j$, both $\nu$ and $\eta$ have at most $k-1$ rows. Since $\nu$ and $\eta$ differ from $\xi$ by at most one square, each is obtained from $\xi$ by removing the unique square in row $k$.
	Thus $\nu=\eta$, and $\nu$ has $k-1$ rows. Since $\xi$ is obtained from $\nu$ by adding a square  in the first column, it follows from rule~\ref{rule:B2prime-col} that $\epsilon_s=1$ and $\rho=\nu=\eta$. Again by Lemma~\ref{lem:J_k}, the rectangle $R(i-1,j-1)$ contains a $J_{k-1}$. This $J_{k-1}$, together with the $1$ occupying the square  $(i,j)$, yields an occurrence of $F_k$. Hence $q$ contains $F_k$, which completes the proof.
\end{proof}
	
We next show how to determine $\EP(q)$ from $\phi_k(q)$
for any $q\in\T_\lambda(F_k)$. Note that~\eqref{eq:rectangle-rows} may not hold for
modified growth diagrams. For example, in the rectangle $R(6,4)$
in Fig.~\figpartref{fig:modified-growth}{b}, we have
$r_3=2>1=r_4$ but $b_3=3>1=b_4$.
We first establish the following lemma.

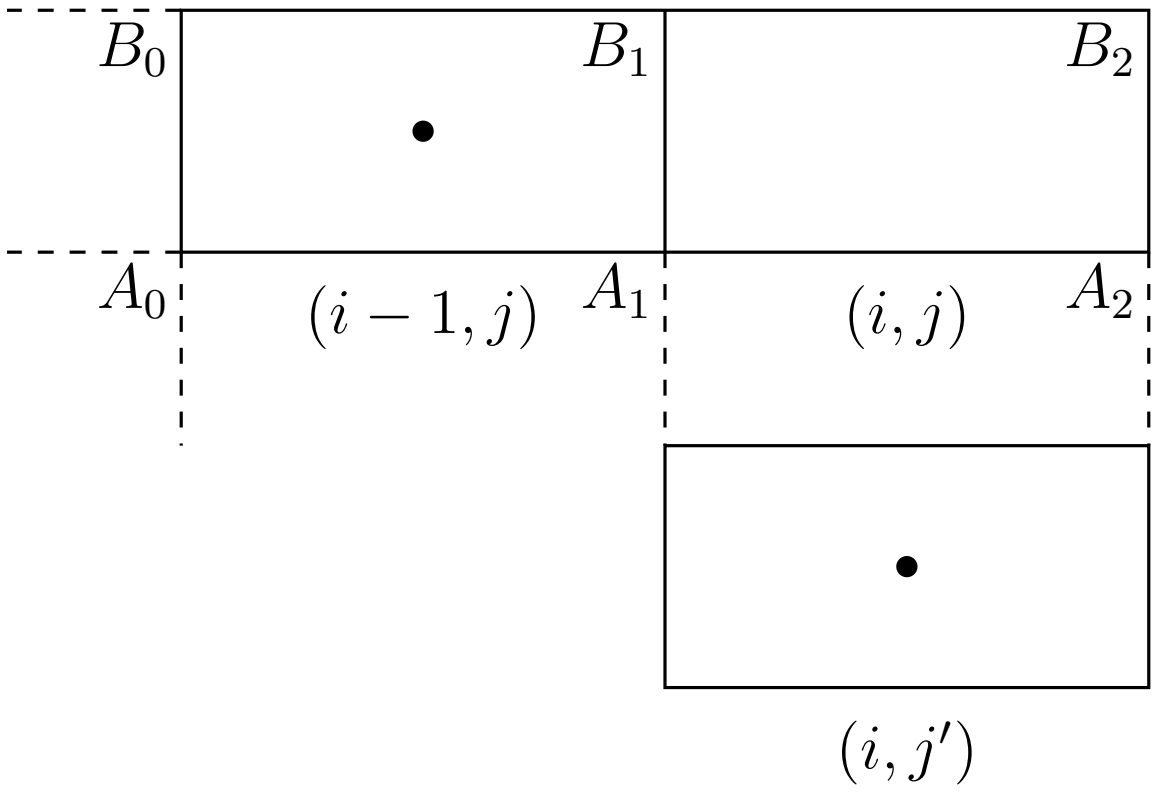
\begin{figure}[H]
	\centering
	\begin{tikzpicture}[
		x=32mm,y=16mm,line width=.6pt,
		part/.style={anchor=north east,inner sep=2pt}]
		
		\draw (0,0) rectangle (2,1);
		\draw (1,0)--(1,1);
		
		\foreach \j in {0,1}
		\draw[dashed] (0,\j)--(-.36,\j);
		\foreach \i in {0,1,2}
		\draw[dashed] (\i,0)--(\i,-.8);
		
		\draw (1,-.8) rectangle (2,-1.8);
		
		\fill (.5,.5) circle[radius=2pt];
		\fill (1.5,-1.3) circle[radius=2pt];
		
		\foreach \i in {0,1,2}{
			\node[part] at (\i,0) {$A_{\i}$};
			\node[part] at (\i,1) {$B_{\i}$};
		}
		
		\node[below=2pt] at (.5,0) {$(i-1,j)$};
		\node[below=2pt] at (1.5,0) {$(i,j)$};
		\node[below=2pt] at (1.5,-1.8) {$(i,j')$};
	\end{tikzpicture}
	\caption{The squares $(i-1,j)$, $(i,j)$ and $(i,j')$
		in $\G_k(q)$, where $j'<j$.}
	\label{fig:dot-step}
\end{figure}

\begin{lemma}\label{obs:dot-step}
	Given $q\in\mathcal{T}_\lambda(F_k)$, let $(i,j)\in\lambda$ and suppose the squares  $(i-1,j)$ and $(i,j')$ contain $1$'s for some $j'<j$. Assume that, in the modified growth diagram $\G_k(q)$,   the labels  of the corners along the bottom and top edges of the squares $(i-1,j)$ and $(i,j)$ are given by  $A_0,A_1,A_2,B_0,B_1,B_2$, as shown in Fig.~\ref{fig:dot-step}.
	Then $B_1$ is obtained from $B_0$ by adding a square to the first row, and $B_2$ is obtained from $B_1$ by adding a square  to  some row $x$ with $x>1$.
\end{lemma}

\begin{proof}
	Since $q$ avoids $F_k$, it follows from  
	Lemma~\ref{lem:J_k} that $A_0$ has fewer
	than $k-1$ rows. By rule~\ref{rule:L4prime-row},
	we have $A_0=B_0=A_1$ and  $B_1$ is obtained from $B_0$ by adding a square to the first row.
	
Since $(i,j')$ contains a $1$ and $j'<j$, it follows
from Fact~\hyperlink{fact:count}{1} in the proof of
Lemma~\ref{lem:modified-growth} that $|A_2|-|A_1|=1$.
	Hence $A_2$ is obtained from $A_1$ by adding a square
	to some row $x'$.
	
	If $x'=1$, then  both $B_1$ and $A_2$ are obtained from $A_1$ by adding a square to the first row, implying that
	$A_2=B_1$.  Recall that $A_0=B_0$ and $B_1$ is obtained from $B_0$ by adding a square to the first row.  Since $A_0$ has fewer than $k-1$ rows,   it follows that $B_1$ has fewer than $k-1$ rows. 
	It follows from
	rule~\ref{rule:L2prime-row} that  $B_2$ is obtained from $B_1$ by adding a square to row $2$. This implies that $x=2$.
	
	If $x'>1$, then $A_2\ne B_1$ and $B_2=B_1\cup A_2$
	by rule~\ref{F4}.   In this case,  one can easily check that $x=x'$. In either case,  we have $x>1$,
	as desired.
\end{proof}
	
	We now establish the following correspondence between
	peaks and valleys.

	\begin{lemma}\label{lem:modified-rectangle-row}
		Let $\lambda$ be a Young diagram with $n$ rows and
		$n$ columns and let $w(\lambda)=w_1w_2\cdots w_{2n}$.
		Let $q=q_1q_2\cdots q_n\in\T_\lambda(F_k)$ and
		$\phi_k(q)=(\mu^0,\mu^1,\ldots,\mu^{2n})$.
		Suppose that the $i$-th $R$ in $w(\lambda)$ occurs
		in position~$t$ and that $w_{t-1}=w_t=w_{t+1}=R$.
		Let $a_{t-1},a_t$ and $a_{t+1}$ denote the row indices 
		of the squares added to $\mu^{t-2},\mu^{t-1}$ and
		$\mu^t$ to obtain $\mu^{t-1},\mu^t$ and $\mu^{t+1}$,
		respectively. Then we have
		\[
		q_{i-1}<q_i>q_{i+1}
		\quad\Longleftrightarrow\quad
		a_{t-1}\geq a_t<a_{t+1}.
		\]
	\end{lemma}

	\begin{proof}
		Since $w_t$ is the $i$-th occurrence of  $R$ in $w(\lambda)$ and
		$w_{t-1}=w_t=w_{t+1}=R$, columns $i-1,i,i+1$ of $\lambda$
		have the same length $L=\lambda^T_i$. Let
		$j_*=\max\{q_{i-1},q_i,q_{i+1}\}$.
		For $j_*\leq j\leq L$, consider the three squares
		$(i-1,j)$, $(i,j)$ and $(i+1,j)$ in $\G_k(q)$.
		Let $B_0,B_1,B_2,B_3$ denote the partitions assigned to
		the corners along their top edges, read from left to right.
		Since the $1$ in each of these columns lies in or below
		row~$j$, it follows from Fact \hyperlink{fact:count}{1} in the proof of 
		Lemma~\ref{lem:modified-growth} that for $\ell=1,2,3$,
		$B_\ell$ is obtained from $B_{\ell-1}$ by adding a square
		to some row $x_\ell$.
		
		When $j=L$, the top edges of these three squares
		correspond to steps $t-1,t,t+1$ of $w(\lambda)$,
		respectively. Thus
		\[
		(B_0,B_1,B_2,B_3)=(\mu^{t-2},\mu^{t-1},\mu^t,\mu^{t+1}),
		\qquad
		(x_1,x_2,x_3)=(a_{t-1},a_t,a_{t+1}).
		\]
		We shall show by induction on $j-j_*$ that
		\[
		q_{i-1}<q_i>q_{i+1}
		\quad\Longleftrightarrow\quad
		x_1\geq x_2<x_3.
		\]
		
		Suppose first that $j=j_*$. If $q_i=j_*$, as shown in
		Fig.~\ref{fig:three-columns}, then $q_{i+1}<j_*$.
		Applying Lemma~\ref{obs:dot-step} to columns $i$ and $i+1$,
		we obtain $x_2=1<x_3$ and hence $x_1\geq x_2<x_3$.
		If $q_{i-1}=j_*$, then $q_i<j_*$ and the same lemma
		applied to columns $i-1$ and $i$ gives $x_1=1<x_2$.
		If $q_{i+1}=j_*$, then $(i+1,j_*)$ contains a $1$.
		Since $q$ avoids $F_k$, it follows from the proof of
		Lemma~\ref{lem:modified-growth} that  $x_3=1$.
		This proves the assertion for $j=j_*$.
		
		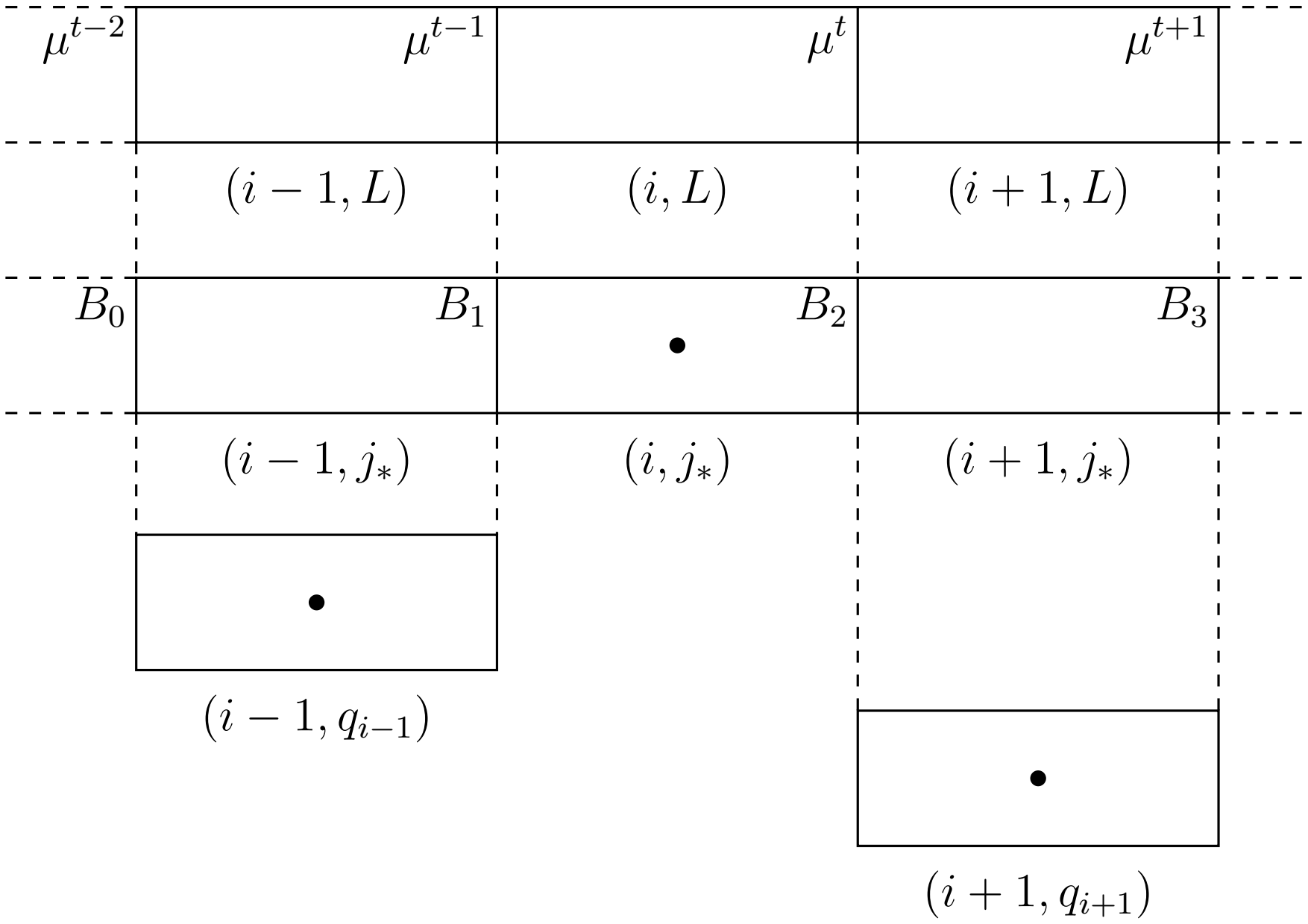
\begin{figure}[H]
			\centering
			\begin{tikzpicture}[
				x=32mm,y=12mm,line width=.6pt,
				part/.style={anchor=north east,inner sep=2pt}]
				
				\foreach \y in {0,2}{
					\draw (0,\y) rectangle (3,\y+1);
					\foreach \x in {1,2}
					\draw (\x,\y)--(\x,\y+1);
					\foreach \z in {0,1}
					\draw[dashed] (0,\y+\z)--(-.38,\y+\z)
					(3,\y+\z)--(3.25,\y+\z);
				}
				\foreach \x/\s in {0/{t-2},1/{t-1},2/t,3/{t+1}}{
					\draw[dashed] (\x,2)--(\x,1);
					\node[part] at (\x,3) {$\mu^{\s}$};
					\node[part] at (\x,1) {$B_{\x}$};
				}
				\foreach \x/\c in {0/{i-1},1/i,2/{i+1}}{
					\node[below=2pt] at (\x+.5,2) {$(\c,L)$};
					\node[below=2pt] at (\x+.5,0) {$(\c,j_*)$};
				}
				
				\fill (1.5,.5) circle[radius=2pt];
				\foreach \x/\y/\c in {0/-.9/{i-1},2/-2.2/{i+1}}{
					\draw[dashed] (\x,0)--(\x,\y) (\x+1,0)--(\x+1,\y);
					\draw (\x,\y) rectangle ++(1,-1);
					\fill (\x+.5,\y-.5) circle[radius=2pt];
					\node[below=2pt] at (\x+.5,\y-1) {$(\c,q_{\c})$};
				}
			\end{tikzpicture}
			\caption{Columns $i-1,i,i+1$ of $\G_k(q)$ when
				$q_{i-1}<q_i>q_{i+1}$ and $q_i=j_*<L$.}
			\label{fig:three-columns}
		\end{figure}
		
		Now suppose that $j_*<j\leq L$.
		Let $A_0,A_1,A_2,A_3$ denote the partitions assigned to
		the corners along the bottom edges of $(i-1,j)$, $(i,j)$
		and $(i+1,j)$ as shown in 	Fig.~\ref{fig:case2-columns}.
		For $\ell=1,2,3$, let $x'_\ell$ denote the row index of
		the square added to $A_{\ell-1}$ to obtain $A_\ell$.
		Since $A_0,A_1,A_2,A_3$ are the labels along the top
		edges of $(i-1,j-1)$, $(i,j-1)$ and $(i+1,j-1)$, the
		induction hypothesis gives $q_{i-1}<q_i>q_{i+1}$ if and only if
		$x'_1\geq x'_2<x'_3$. Thus it suffices to show that
		\[
		x'_1\geq x'_2<x'_3
		\quad\Longleftrightarrow\quad
		x_1\geq x_2<x_3.
		\]
		
		Let $(d,j)$ be the square containing the $1$ in row~$j$.
		Since $j>j_*$, either $d>i+1$ or $d<i-1$.
		If $d>i+1$, then $A_\ell=B_\ell$ for $0\leq\ell\leq3$
		and hence $x'_\ell=x_\ell$ for $1\leq\ell\leq3$.
		We may therefore assume that $d<i-1$, as shown in
		Fig.~\ref{fig:case2-columns}. In this case, $B_\ell$ is
		obtained from $A_\ell$ by adding a square for each
		$0\leq\ell\leq3$ by Fact \hyperlink{fact:count}{$1$} in the proof of Lemma \ref{lem:modified-growth}.
		
		\begin{figure}[H]
			\centering
			\begin{tikzpicture}[
				x=31mm,y=16mm,line width=.6pt,
				part/.style={anchor=north east,inner sep=2pt}]
				\draw (0,0) rectangle (3,1)
				(1,0)--(1,1) (2,0)--(2,1);
				\foreach \x in {0,1,2,3}{
					\node[part] at (\x,0) {$A_{\x}$};
					\node[part] at (\x,1) {$B_{\x}$};
					\draw[dashed] (\x,0)--(\x,-.8);
				}
				\foreach \x/\c in {0/{i-1},1/i,2/{i+1}}
				\node[below=2pt] at (\x+.5,0) {$(\c,j)$};
				
				\draw (-1.5,0) rectangle (-.5,1);
				\fill (-1,.5) circle[radius=2pt];
				\node[below=2pt] at (-1,0) {$(d,j)$};
				\foreach \y in {0,1}
				\draw[dashed] (-1.78,\y)--(-1.5,\y)
				(-.5,\y)--(0,\y) (3,\y)--(3.23,\y);
				\foreach \x in {-1.5,-.5}
				\draw[dashed] (\x,0)--(\x,-.8);
			\end{tikzpicture}
			\caption{The labels in row $j$ when $j>j_*$ and $d<i-1$.}
			\label{fig:case2-columns}
		\end{figure}
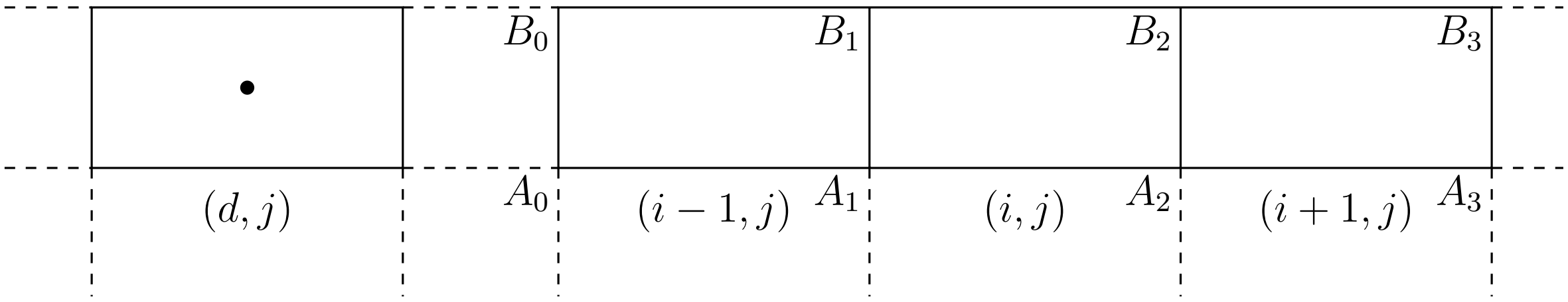
		
		Since $q$ avoids $F_k$, it follows from the proof of
		Lemma~\ref{lem:modified-growth} that each partition
		in $\G_k(q)$ has at most $k-1$ rows. In view of
		$B_0\subsetneq B_1\subsetneq B_2$, we consider the
		following four cases.
		
		\begin{description}[
			style=nextline, font=\normalfont,
			leftmargin=2em, labelindent=0pt, labelsep=0pt,
			listparindent=0pt, parsep=.3\baselineskip,
			itemsep=.75\baselineskip, topsep=.65\baselineskip,
			partopsep=0pt]
			\item[\textbf{\hypertarget{case:first}{Case 1.}} $B_0,B_1$ and $B_2$ each have at most $k-2$ rows.]
			Consider the rectangles $R(i+1,j-1)$ and $R(i+1,j)$.
			For each square in either rectangle, the partition  at its upper left corner is contained in $B_2$.
			Thus the ordinary local forward rules apply in both
			rectangles. Since $j>j_*$, the last
			three columns of each rectangle contain $1$'s in
			rows $q_{i-1},q_i,q_{i+1}$, respectively.
			By~\eqref{eq:rectangle-rows}, we have
			\[
			x'_1\geq x'_2<x'_3
			\quad\Longleftrightarrow\quad q_{i-1}<q_i>q_{i+1}
			\quad\Longleftrightarrow\quad x_1\geq x_2<x_3.
			\]
			
			\item[\textbf{\hypertarget{case:second}{Case 2.}} $B_0,B_1$ and $B_2$ each have $k-1$ rows.]

			For $\ell=1,2$, let $y'_\ell$ and $y_\ell$ denote
			the column indices  of the squares added to $A_{\ell-1}$
			and $B_{\ell-1}$ to obtain $A_\ell$ and $B_\ell$,
			respectively. Let $z_1$ denote the column index of the square added
			to $A_1$ to obtain $B_1$, as shown in
			Fig.~\ref{fig:case2-indices}.
			
			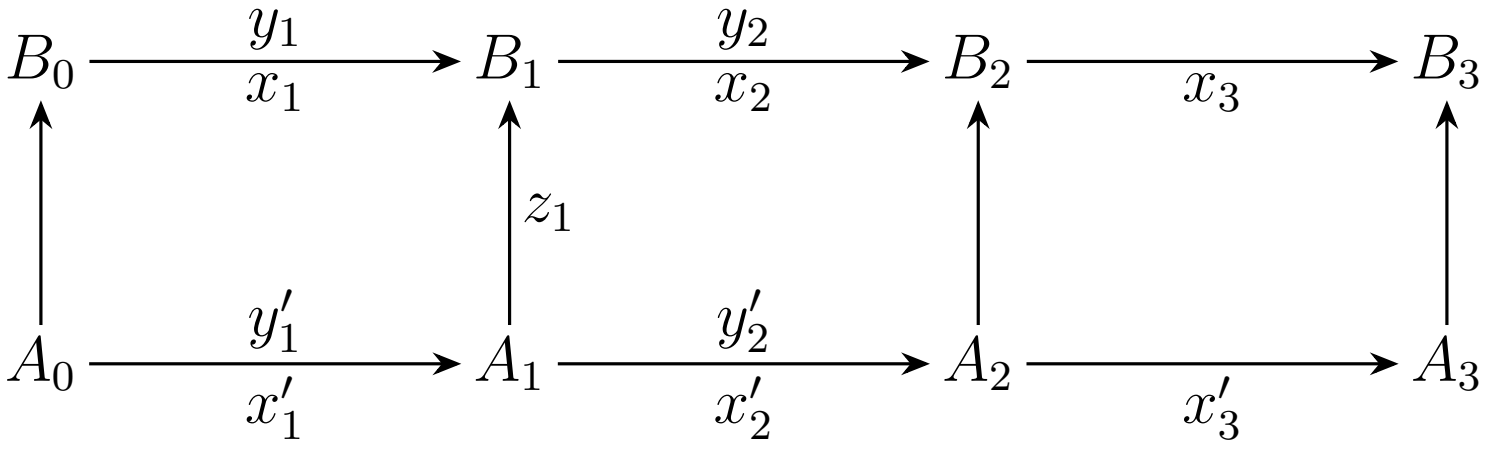
\begin{figure}[H]
				\centering
				\begin{tikzpicture}[
					x=31mm,y=20mm,inner sep=2pt,line width=.6pt,
					stepedge/.style={
						-{Stealth[length=1.9mm,width=1.5mm]}}]
					
					\foreach \i in {0,1,2,3}{
						\node (A\i) at (\i,0) {$A_{\i}$};
						\node (B\i) at (\i,1) {$B_{\i}$};
					}
					
					\foreach \i/\j in {0/1,1/2}{
						\draw[stepedge] (B\i) --
						node[above] {$y_{\j}$}
						node[below] {$x_{\j}$} (B\j);
						\draw[stepedge] (A\i) --
						node[above] {$y'_{\j}$}
						node[below] {$x'_{\j}$} (A\j);
					}
					
					\draw[stepedge] (B2)--node[below] {$x_3$} (B3);
					\draw[stepedge] (A2)--node[below] {$x'_3$} (A3);
					
					\draw[stepedge] (A0)--(B0);
					\draw[stepedge] (A1)--node[right] {$z_1$} (B1);
					\draw[stepedge] (A2)--(B2);
					\draw[stepedge] (A3)--(B3);
				\end{tikzpicture}
				\caption{The row and column indices used in Case~\protect\hyperlink{case:second}{2}.}
				\label{fig:case2-indices}
			\end{figure}
			
		\noindent{\bf \hypertarget{claim:columns}{Claim 1:}}
		$y'_1<y'_2$ if and only if $y_1<y_2$.
		
		For $\ell=1,2$, since $B_{\ell-1}$ has $k-1$ rows,
		it follows from rules~\ref{rule:L2prime-col} and~\ref{F4}
		that
		\[
		y_\ell=
		\begin{cases}
			y'_\ell+1, & \text{if } A_\ell=B_{\ell-1},\\
			y'_\ell,   & \text{if } A_\ell\ne B_{\ell-1}.
		\end{cases}
		\]
		Clearly, the assertion holds if $A_1=B_0$ and $A_2=B_1$,
		or if $A_1\ne B_0$ and $A_2\ne B_1$.
		It remains to consider the following two cases.
		
		Suppose first that $A_1=B_0$ and $A_2\ne B_1$.
		By rule~\ref{rule:L2prime-col}, we have
		$y_1=z_1=y'_1+1$. Since $A_2$ and $B_1$ are obtained
		from $A_1$ by adding two distinct squares, these two
		squares lie in different columns. Thus $y'_2\ne z_1$.
		It follows that $y_2=y'_2\ne  y_1$. Hence
		\[
		y'_1<y'_2
		\quad\Longleftrightarrow\quad
		y_1\leq y_2
		\quad\Longleftrightarrow\quad
		y_1<y_2.
		\]
		
		Now suppose that $A_1\ne B_0$ and $A_2=B_1$.
		By rule~\ref{F4}, we have $B_1=A_1\cup B_0$ and
		$y_1=y'_1$. Since $A_1$ and $B_0$ are obtained from
		$A_0$ by adding two distinct squares, we have
		$y'_1\ne z_1$. On the other hand, since $A_2=B_1$,
		we have $y'_2=z_1$ and $y_2=y'_2+1$.
		Thus $y'_1\ne y'_2$. Hence
		\[
		y_1<y_2
		\quad\Longleftrightarrow\quad
		y'_1\leq y'_2
		\quad\Longleftrightarrow\quad
		y'_1<y'_2.
		\]
		This completes the proof of Claim~\hyperlink{claim:columns}{1}.

			Note that when two squares are successively added to
			a partition, the column index of the second square is
			greater than that of the first if and only if the row
			index of the second square is less than or equal to
			that of the first.
			Thus, by Claim \hyperlink{claim:columns}{1}, we deduce that 
			\[
			x'_1\geq x'_2
			\quad\Longleftrightarrow\quad y'_1<y'_2
			\quad\Longleftrightarrow\quad y_1<y_2
			\quad\Longleftrightarrow\quad x_1\geq x_2.
			\]
			 Since $B_1$ and $B_2$ also have
			$k-1$ rows, by the same reasoning, one can verify that  \[
			x'_2\geq x'_3
		\quad \Longleftrightarrow\quad x_2\geq x_3.
			\]
			
			\item[\textbf{Case 3.} $B_0$ and $B_1$ each have at most $k-2$ rows, while $B_2$ has $k-1$ rows.]
			Since $B_2$ is obtained from $B_1$ by adding a square,
			$B_1$ has $k-2$ rows and $x_1<x_2=k-1$.
			As in Case~\hyperlink{case:first}{1}, the ordinary local forward rules apply in
			$R(i,j-1)$ and $R(i,j)$.
			By~\eqref{eq:rectangle-rows}, $x_1<x_2$ implies
			$q_{i-1}>q_i$, which in turn implies $x'_1<x'_2$.   In this case, we have $x_1<x_2$ and $x'_1<x'_2$.  Thus neither $x'_1\geq x'_2<x'_3$ nor
			$x_1\geq x_2<x_3$ holds.

			\item[\textbf{Case 4.} $B_0$ has at most $k-2$ rows, while $B_1$ and $B_2$ both have $k-1$ rows.]
			In this case, $B_0$ has $k-2$ rows and $x_1=k-1\geq x_2$.
			If $A_1=B_0$, then $x'_1=x_1-1=k-2$ by
			rule~\ref{rule:L2prime-row}. Otherwise, $B_1=A_1\cup B_0$
			by rule~\ref{F4} and hence $x'_1=x_1=k-1$.
			
			Since $B_1$ and $B_2$ both have $k-1$ rows,  by the same reasoning as 
			  in Case~\hyperlink{case:second}{2}, one can verify that
			$x'_2<x'_3$ if and only if $x_2<x_3$. Moreover, if
			$x'_2<x'_3$, then $x'_2\leq k-2\leq x'_1$ since
			$x'_3\leq k-1$. Hence
			\[
			x'_1\geq x'_2<x'_3
			\quad\Longleftrightarrow\quad x'_2<x'_3
			\quad\Longleftrightarrow\quad x_2<x_3
			\quad\Longleftrightarrow\quad x_1\geq x_2<x_3.
			\]
		\end{description}
		This completes the induction. Taking $j=L$ gives the
		desired result.
	\end{proof}

	\begin{lemma}\label{lem:modified-growth-epeak}
		Let $\lambda$ be a Young diagram with $n$ rows and
		$n$ columns. For $q=q_1\cdots q_n\in\T_\lambda(F_k)$,
		let $\phi_k(q)=(\mu^0,\mu^1,\ldots,\mu^{2n})$.
		If the $i$-th $R$ in $w(\lambda)$ occurs in
		position~$t$, then
		\[
		i\in\Peak(q)\quad\Longleftrightarrow\quad
		t\in\Val(\phi_k(q)).
		\]
		Moreover, if $n\geq2$, then $1\in\EP(q)$ if and
		only if $\mu^2=11$.
	\end{lemma}
	
	\begin{proof}
		Write $w(\lambda)=w_1w_2\cdots w_{2n}$.
		If $i=1$ or $i=n$, then $i\notin\Peak(q)$ and
		$t\notin\Val(\phi_k(q))$. For $1<i<n$, columns
		$i-1,i,i+1$ have the same length if and only if
		$w_{t-1}=w_t=w_{t+1}=R$. Hence the first assertion
		follows from Lemma~\ref{lem:modified-rectangle-row}
		and the definitions of peaks and valleys.
		
		Suppose that $n\geq2$. If the first two columns have
		different lengths, then $1\notin\EP(q)$ and
		$\mu^2=\varnothing$. Otherwise, both columns have
		length $n$. By Fact \hyperlink{fact:count}{1} in the proof of Lemma~\ref{lem:modified-growth},  the partition assigned to the upper right corner of
		each square in $R(1,n)$ has fewer than $k-1$ rows.
		Thus the ordinary local forward rules apply in $R(2,n)$.
		Since $\mu^1=1$, it follows from~\eqref{eq:rectangle-rows}
		that $\mu^2=11$ if and only if $q_1>q_2$, as desired.
	\end{proof}

	By Lemma~\ref{lem:modified-growth} and
	Lemma~\ref{lem:modified-growth-epeak}, we deduce
	the following result.
		\begin{theorem}\label{thm:modified-growth-bijection}
		Let $\lambda$ be a   Young diagram with $n$ rows and
		$n$ columns. The map $\phi_k$ induces a bijection between
		$\T_\lambda(F_k)$ and $\OO_{\lambda,k-1}$.
		For any $q=q_1\cdots q_n\in\T_\lambda(F_k)$, let
		$U=\phi_k(q)=(\mu^0,\mu^1,\ldots,\mu^{2n})$.
		If the $i$-th $R$ in $w(\lambda)$ occurs in
		position~$t$, then
		\[
		i\in\Peak(q)\quad\Longleftrightarrow\quad t\in\Val(U).
		\]
		Moreover, if $n\geq2$, then $1\in\EP(q)$ if and
		only if $\mu^2=11$.
	\end{theorem}
	
The symmetry of   the modified local forward rules  ensures that 
 $\phi_k(q^{-1})=(\phi_k(q))^r$ 
	for any transversal $q$ of a  Young
	diagram $\lambda$.  Combining this with Theorem~\ref{thm:modified-growth-bijection},
	we obtain the following property of the map $\phi_k$.

	\begin{theorem}\label{thm:modified-growth-epeak-sym}
		Let $\lambda$ be a self-conjugate Young diagram with
		$n$ columns. The map $\phi_k$ induces a bijection between
		$\ST_\lambda(F_k)$ and $\SO_{\lambda,k-1}$.
		For any $q=q_1\cdots q_n\in\ST_\lambda(F_k)$, let
		$U=\phi_k(q)=(\mu^0,\mu^1,\ldots,\mu^{2n})$.
		If the $i$-th $R$ in $w(\lambda)$ occurs in
		position~$t$, then
		\[
		i\in\Peak(q)\quad\Longleftrightarrow\quad t\in\Val(U).
		\]
		Moreover, if $n\geq2$, then $1\in\EP(q)$ if and
		only if $\mu^2=11$.
	\end{theorem}

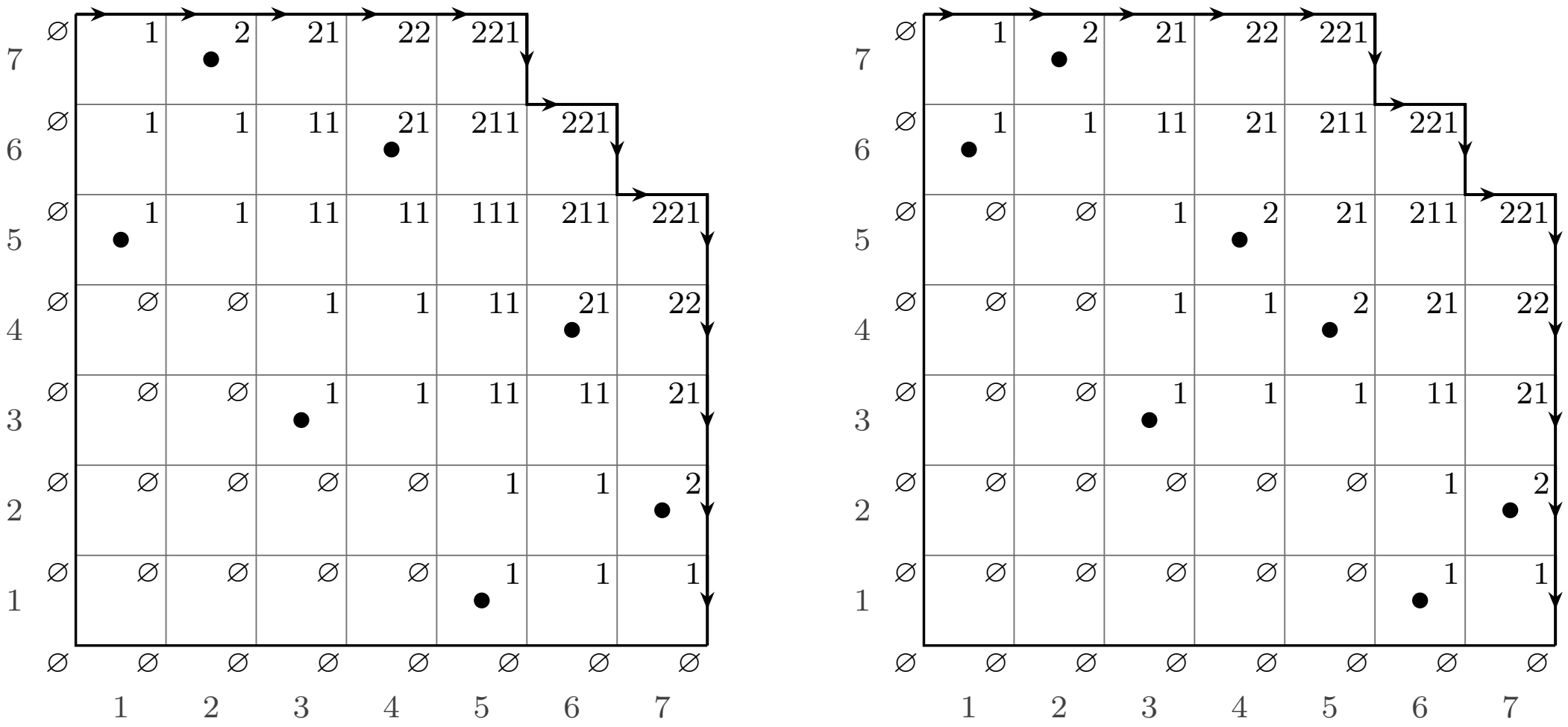
\begin{figure}[htbp]
		\centering
		\begin{tikzpicture}[
			x=8mm,y=8mm,
			part/.style={font=\scriptsize,anchor=north east,
				inner xsep=1.2pt,inner ysep=1.8pt},
			index/.style={font=\scriptsize,text=black!75},
			stepedge/.style={line width=.75pt,
				-{Stealth[length=1.55mm,width=1.25mm]}}]
			\foreach \panel/\offset in {0/0,1/9.4}{
				\begin{scope}[shift={(\offset,0)}]
					\foreach \i/\len in {1/7,2/7,3/7,4/7,5/7,6/6,7/5}{
						\draw[black!55,line width=.35pt]
						(0,\i)--(\len,\i) (\i,0)--(\i,\len);
						\node[index] at (\i-.5,-.68) {$\i$};
						\node[index] at (-.68,\i-.5) {$\i$};
					}
					\draw[line width=.65pt] (0,7)--(0,0)--(7,0);
					\draw[line width=.75pt]
					(0,7)--(5,7)--(5,6)--(6,6)--(6,5)--(7,5)--(7,0);
					\node[part] at (0,0) {$\varnothing$};
					\foreach \i in {1,...,7}{
						\node[part] at (\i,0) {$\varnothing$};
						\node[part] at (0,\i) {$\varnothing$};
					}
					\foreach \i/\len in {1/7,2/7,3/7,4/7,5/7,6/6,7/5}{
						\draw[stepedge] (\i-1,\len)--(\i-.64,\len);
						\draw[stepedge] (\len,\i)--(\len,\i-.60);
					}
					\ifnum\panel=0
					\def\entries{5,7,3,6,1,4,2}
					\def\labelsbyrow{%
						7/{1,2,21,22,221},
						6/{1,1,11,21,211,221},
						5/{1,1,11,11,111,211,221},
						4/{0,0,1,1,11,21,22},
						3/{0,0,1,1,11,11,21},
						2/{0,0,0,0,1,1,2},
						1/{0,0,0,0,1,1,1}}
					\node[font=\small] at (3.5,-1.32) {(a) $p=5736142$};
					\else
					\def\entries{6,7,3,5,4,1,2}
					\def\labelsbyrow{%
						7/{1,2,21,22,221},
						6/{1,1,11,21,211,221},
						5/{0,0,1,2,21,211,221},
						4/{0,0,1,1,2,21,22},
						3/{0,0,1,1,1,11,21},
						2/{0,0,0,0,0,1,2},
						1/{0,0,0,0,0,1,1}}
					\node[font=\small] at (3.5,-1.32) {(b) $q=6735412$};
					\fi
					\foreach \j [count=\i] in \entries
					\fill (\i-.5,\j-.5) circle[radius=2pt];
					\foreach \y/\rowlist in \labelsbyrow{
						\foreach \v [count=\x] in \rowlist
						\node[part] at (\x,\y)
						{$\ifnum\v=0 \varnothing\else\v\fi$};
					}
				\end{scope}
			}
		\end{tikzpicture}
		\caption{The growth diagram $\G(p)$ and the modified growth diagram $\G_4(q)$.}
		\label{fig:symmetric-growth}
	\end{figure}

	For example, let $k=4$ and $\lambda=7777765$.
	Fig.~\figpartref{fig:symmetric-growth}{b} shows the modified
	growth diagram $\G_4(q)$ of the symmetric transversal
	$q=6735412$. As in Fig.~\figpartref{fig:symmetric-growth}{a},
	the labels along the right/up border of $\lambda$ form
	a symmetric oscillating tableau.
	
	Given a Young diagram $\lambda$, define
	\[
	\Phi_{\lambda,k}=\phi_k^{-1}\circ\phi\colon
	\T_\lambda(J_k)\longrightarrow\T_\lambda(F_k).
	\]
	 
	Consider again the symmetric transversals $p=5736142$
	and $q=6735412$ shown in Fig.~\ref{fig:symmetric-growth}.
	Comparing the labels along the right/up border of $\lambda$
	in Fig.~\figpartref{fig:symmetric-growth}{a}
	and~\hyperref[fig:symmetric-growth]{(b)}, we see that
	$\phi(p)=\phi_4(q)$. Hence $\Phi_{\lambda,4}(p)=q$.
	Note that $\EP(p)=\EP(q)=\{2,4\}$.

\begin{proof}[\normalfont\bfseries Proof of Theorems~\ref{thm:main} and~\ref{thm:main-sym}]
	By Theorems~\ref{thm:growth-epeak} and
	\ref{thm:modified-growth-bijection}, $\Phi_{\lambda,k}$
	is a bijection between $\T_\lambda(J_k)$ and $\T_\lambda(F_k)$.
	For any $p\in\T_\lambda(J_k)$, let
	$q=\Phi_{\lambda,k}(p)=\phi_k^{-1}(\phi(p))$.
	Since $\phi(p)=\phi_k(q)$, it follows from Theorems~\ref{thm:growth-epeak} and
	\ref{thm:modified-growth-bijection} that $\EP(p)=\EP(q)$.
	This proves Theorem~\ref{thm:main}.
	
	Recall that
	\[
	\phi(p^{-1})=(\phi(p))^r
	\quad\text{and}\quad
	\phi_k(q^{-1})=(\phi_k(q))^r.
	\]
	Since $J_k$ and $F_k$ are involutions, we have
	$p^{-1}\in\T_{\lambda^T}(J_k)$ and
	$q^{-1}\in\T_{\lambda^T}(F_k)$.
	By the definition of $\Phi_{\lambda^T,k}$, we obtain
	\[
	\begin{aligned}
		\Phi_{\lambda^T,k}(p^{-1})
		&=\phi_k^{-1}(\phi(p^{-1}))\\
		&=\phi_k^{-1}((\phi(p))^r)\\
		&=\phi_k^{-1}((\phi_k(q))^r)\\
		&=\phi_k^{-1}(\phi_k(q^{-1}))\\
		&=q^{-1}.
	\end{aligned}
	\]
	Since $q=\Phi_{\lambda,k}(p)$, we have
	\begin{equation}\label{eq:Phi-transpose}
		\Phi_{\lambda^T,k}(p^{-1})=(\Phi_{\lambda,k}(p))^{-1}.
	\end{equation}
	Hence, if $\lambda$ is self-conjugate, then $p=p^{-1}$
	if and only if $q=q^{-1}$ by the injectivity of
	$\Phi_{\lambda,k}$. This completes the proof of
	Theorem~\ref{thm:main-sym}.
\end{proof}

	\section{Proofs of Proposition~\ref{prop:extension-general} and
		Corollary~\ref{cor:reverse-alternating}}
	\label{sec:extensions}

	We shall need the following result of Zhou and Yan.

	\begin{theorem}[{\cite[Theorem~3.15]{SetValued}}]\label{thm:zy-peak-extension}
		Let $\alpha$, $\beta$ and $\tau$ be permutations.
		Suppose that the peak set is equidistributed over
		$\T_\mu(\alpha)$ and $\T_\mu(\beta)$ for every
		Young diagram $\mu$. Then for any Young diagram
		$\lambda$, there exists a peak set preserving bijection
		between $\T_\lambda(\alpha\oplus\tau)$ and
		$\T_\lambda(\beta\oplus\tau)$.
	\end{theorem}

In the following, we give a brief description of the bijections of Zhou and Yan that are employed in the proofs of Theorem~\ref{thm:zy-peak-extension} and Proposition~\ref{prop:extension}. Suppose that $\tau$ is nonempty.
	For each Young diagram $\mu$, let
	$\delta_\mu\colon\T_\mu(\alpha)\longrightarrow\T_\mu(\beta)$
	be a peak set preserving bijection.

	Given $p\in\T_\lambda(\alpha\oplus\tau)$, color a square $(i,j)$ white
	if an occurrence of $\tau$ in $p$ lies strictly above and to
	the right of $(i,j)$, and gray otherwise. For each gray square
	containing a $1$, color its row and column gray. Delete the
	gray squares and their contents. If no white square remains,
	let $\Theta(p)=p$. Otherwise, the remaining filling is a
	transversal $p'\in\T_\mu(\alpha)$ of a Young diagram $\mu$.
	Replace $p'$ by $q'=\delta_\mu(p')$ and restore the gray squares
	and their contents to obtain $q=\Theta(p)\in\T_\lambda(\beta\oplus\tau)$.

	Under the hypotheses of Proposition~\ref{prop:extension}, Zhou and
	Yan~\cite[Theorem~3.9]{ZY} use occurrences of $\tau$ or $\tau^{-1}$
	in the coloring rule for $p\in\ST_\lambda(\alpha\oplus\tau)$.
	Thus $\mu$ is self-conjugate and $p'$ is symmetric. Replacing
	$\delta_\mu$ by an exterior peak set preserving bijection
	$\hat{\delta}_\mu\colon\ST_\mu(\alpha)\longrightarrow\ST_\mu(\beta)$
	gives the corresponding bijection $\hat{\Theta}$.

	Fig.~\ref{fig:extension-example} illustrates $\Theta$ for
	$\lambda=999998866$, $\tau=1$ and $\delta_\mu=\Phi_{\mu,4}$.
	Here $\mu=666652$ and $\Phi_{\mu,4}(632514)=643521$ by
	Figs.~\figpartref{fig:growth}{b} and~\figpartref{fig:modified-growth}{b}.
	Hence $\Theta(839261745)=849362715$.

	\begingroup\setlength{\intextsep}{6pt}
		\begin{figure}[H]
			\centering
			\begin{tikzpicture}[
				x=4mm,y=4mm,
				gridline/.style={draw=black!65,line width=.35pt},
				outline/.style={line width=.65pt},
				stepedge/.style={line width=.65pt,
					-{Stealth[length=1.75mm,width=1.4mm]}},
				tag/.style={font=\small,anchor=north,inner sep=1pt}]
				\def\fullshape{(0,0)--(9,0)--(9,5)--(8,5)
					--(8,7)--(6,7)--(6,9)--(0,9)--cycle}
				\def\reducedshape{(0,0)--(6,0)--(6,4)--(5,4)
					--(5,5)--(2,5)--(2,6)--(0,6)--cycle}
				
				\foreach \offset/\entries/\lab in {
					0/{8,3,9,2,6,1,7,4,5}/{p\in\T_\lambda(4321\oplus1)},
					31/{8,4,9,3,6,2,7,1,5}/{q\in\T_\lambda(3214\oplus1)}}{
					\begin{scope}[shift={(\offset,0)}]
						\fill[black!28] \fullshape;
						\fill[white] (0,0) rectangle (2,4)
						(3,0) rectangle (6,4) (7,0) rectangle (8,4)
						(0,5) rectangle (2,6) (3,5) rectangle (6,6)
						(0,7) rectangle (2,8);
						\begin{scope}
							\clip \fullshape;
							\draw[gridline,step=1] (0,0) grid (9,9);
						\end{scope}
						\draw[outline] \fullshape;
						\foreach \j [count=\i] in \entries
						\fill (\i-.5,\j-.5) circle[radius=1.65pt];
						\node[tag] at (4.5,-.35) {$\lab$};
					\end{scope}
				}
				
				\foreach \offset/\entries/\lab in {
					12.15/{6,3,2,5,1,4}/{p'\in\T_\mu(4321)},
					21.85/{6,4,3,5,2,1}/{q'\in\T_\mu(3214)}}{
					\begin{scope}[shift={(\offset,1.5)}]
						\begin{scope}
							\clip \reducedshape;
							\draw[gridline,step=1] (0,0) grid (6,6);
						\end{scope}
						\draw[outline] \reducedshape;
						\foreach \j [count=\i] in \entries
						\fill (\i-.5,\j-.5) circle[radius=1.65pt];
						\node[tag] at (3,-.35) {$\lab$};
					\end{scope}
				}
				
				\draw[stepedge] (9.5,4.5)--(11.65,4.5);
				\draw[stepedge] (18.65,4.5)--node[above] {$\delta_\mu$} (21.35,4.5);
				\draw[stepedge] (28.35,4.5)--(30.5,4.5);
			\end{tikzpicture}
			\caption{An example of the bijection $\Theta$ with
				$\EP(p)=\EP(q)=\{1,3,5\}$.}
			\label{fig:extension-example}
		\end{figure}
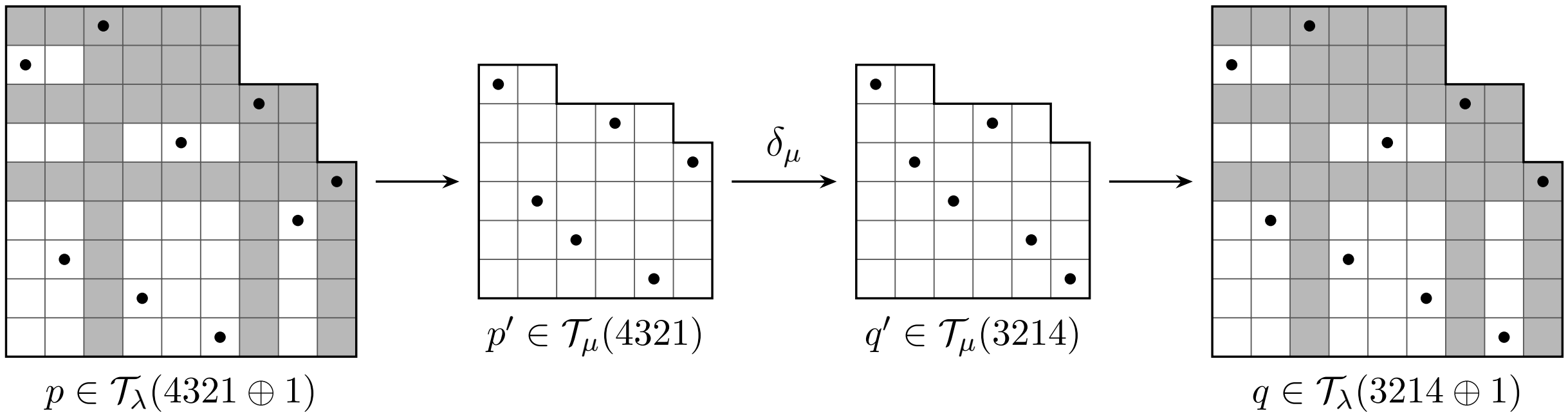
		\endgroup

	\begin{proof}[\normalfont\bfseries Proof of Proposition~\ref{prop:extension-general}]
		The case $\tau=\emptyword$ is clear. Otherwise, choose each
		$\delta_\mu$ to  be  the exterior peak set preserving bijection. For
		$p=p_1\cdots p_n\in\T_\lambda(\alpha\oplus\tau)$, let
		$q=q_1\cdots q_n=\Theta(p)$.
		Since $\Peak(p)=\Peak(q)$ by the proof of~\cite[Theorem~3.15]{SetValued},
		it suffices to show that $p_1>p_2$ if and only if $q_1>q_2$
		when $n\geq2$ and the first two columns of $\lambda$ have the same length.

		As in the proof of~\cite[Theorem~1.10]{ZY}, observe that
		$(1,j)$ and $(2,j)$ have the same initial color for $j\geq p_2$,
		since the $1$'s of  an occurrence of $\tau$ strictly above row~$p_2$  cannot be located in column $2$. If $(1,p_1)$ or $(2,p_2)$ is gray,
		so are all the squares in the other column at or above its row.
		The assertion follows since the entries in the gray squares
		remain unchanged.

		If both $1$'s are white, the first two columns are initially
		white up to row~$p_2$ and hence have the same length in $\mu$.
		Since $\EP(p')=\EP(q')$, we have $p'_1>p'_2$ if and only if
		$q'_1>q'_2$. Restoring the gray squares gives the desired result.
	\end{proof}

	\begin{proof}[\normalfont\bfseries Proof of Corollary~\ref{cor:reverse-alternating}]
		As in the proof of~\cite[Theorem~1.4]{ZY}, let $\lambda$ be the $n\times n$ square diagram. By
		Theorems~\ref{thm:main} and~\ref{thm:main-sym}, we may take
		$\delta_\mu=\Phi_{\mu,k}$ and $\hat{\delta}_\mu$ to be its
		restriction to $\ST_\mu(J_k)$.
		For $p\in\S_n(J_k\oplus\tau)$ (resp.\ $\I_n(J_k\oplus\tau)$),
		let $q=\Theta(p)$ (resp.\ $\hat{\Theta}(p)$).
		Since $\EP(p)=\EP(q)$, it remains to compare the last two
		entries for odd $n\geq3$. As $\tau$ is nonempty, the last
		column and all squares $(n-1,j)$ with $j\geq p_n$ are gray.
		Hence $q_n=p_n$ and $p_{n-1}<p_n$ if and only if
		$q_{n-1}<q_n$. Thus $p$ is reverse alternating if and only
		if $q$ is reverse alternating.
	\end{proof}

  \section*{Acknowledgments}
 This work was supported by the National Natural   Science Foundation of China  (grants 12471318).
 
 \section*{Declaration of generative AI use}
 During the preparation of this manuscript, the authors used an AI-assisted tool for language polishing and grammar checking to improve the readability and clarity of the text. AI assistance was also employed to check and verify the examples contained in the manuscript. The authors take full academic responsibility for the entire manuscript.


\begin{thebibliography}{99}
		\setlength{\itemsep}{0.55\baselineskip}
		\setlength{\parskip}{0pt}
		\setlength{\rightskip}{0pt plus 4em}
		
		\bibitem{ABN}
		M.~Aguiar, N.~Bergeron, and K.~Nyman,
		The peak algebra and the descent algebras of types~$B$~and~$D$,
		\textit{Trans. Amer. Math. Soc.}, \textbf{356}~(2004), \mbox{2781--2824}.
		
		\bibitem{BabsonWest}
		E.~Babson and J.~West,
		The permutations $123p_4\cdots p_m$ and $321p_4\cdots p_m$
		are Wilf-equivalent,
		\textit{Graphs Combin.}, \textbf{16}~(2000), \mbox{373--380}.
		
		\bibitem{BWX}
		J.~Backelin, J.~West, and G.~Xin,
		Wilf-equivalence for singleton classes,
		\textit{Adv. Appl. Math.}, \textbf{38}~(2007), \mbox{133--148}.
		
		\bibitem{BBCS}
		M.~Barnabei, F.~Bonetti, N.~Castronuovo, and M.~Silimbani,
		Pattern avoiding alternating involutions,
		\textit{Enumer. Combin. Appl.}, \textbf{3}(1)~(2023), Article~S2R4.
		
		\bibitem{Berele}
		A.~Berele,
		A Schensted-type correspondence for the symplectic group,
		\mbox{\textit{J. Combin. Theory Ser.~A}}, \textbf{43}~(1986), \mbox{320--328}.
		
		\bibitem{BloomMaj}
		J.~Bloom,
		A refinement of Wilf-equivalence for patterns of length~4,
		\textit{J. Combin. Theory Ser.~A}, \textbf{124}~(2014), \mbox{166--177}.
		
		\bibitem{BS}
		J.~Bloom and D.~Saracino,
		Modified growth diagrams, permutation pivots, and the BWX~map~$\phi^*$,
		\mbox{\textit{J. Combin. Theory Ser.~A}}, \textbf{119}~(2012), \mbox{1280--1298}.
		
		\bibitem{BMS}
		M.~Bousquet-M\'elou and E.~Steingr\'{\i}msson,
		Decreasing subsequences in permutations and Wilf equivalence for involutions,
		\textit{J.~Algebraic Combin.}, \textbf{22}~(2005), \mbox{383--409}.
		
		\bibitem{DRS}
		E.~Deutsch, A.~Robertson, and D.~Saracino,
		Refined restricted involutions,
		\textit{European J. Combin.}, \textbf{28}~(2007), \mbox{481--498}.
		
		\bibitem{DDJSS}
		T.~Dokos, T.~Dwyer, B.P.~Johnson, B.E.~Sagan, and K.~Selsor,
		Permutation patterns and statistics,
		\textit{Discrete Math.}, \textbf{312}~(2012), \mbox{2760--2775}.
		
		\bibitem{fomin1986generalized}
		S. Fomin, On generalized Robinson--Schensted--Knuth correspondence,
		\textit{Zapiski Nauchn. Sem. LOMI}, \textbf{155}~(1986), \mbox{156--175}.
		
		
		\bibitem{Fomin}
		S.~Fomin,
		Schensted algorithms for dual graded graphs,
		\textit{J.~Algebraic Combin.}, \textbf{4}~(1995), \mbox{5--45}.
		
		\bibitem{Jaggard}
		A.D.~Jaggard,
		Prefix exchanging and pattern avoidance by involutions,
		\textit{Electron. J.~Combin.}, \textbf{9}(2)~(2003), R16.
		
		\bibitem{Knuth}
		D.E.~Knuth,
		The art of computer programming, \textit{Fundamental algorithms},
		vol.~1, \mbox{Addison-Wesley}, Reading, MA,~1968.
		
		\bibitem{Kra}
		C.~Krattenthaler,
		Growth diagrams, and increasing and decreasing chains in fillings of Ferrers shapes,
		\textit{Adv. Appl. Math.}, \textbf{37}~(2006), \mbox{404--431}.
		
		\bibitem{Schensted}
		C.~Schensted,
		Longest increasing and decreasing subsequences,
		\textit{Canad. J. Math.}, \textbf{13}~(1961), \mbox{179--191}.
		
		
		\bibitem{SS}
		R.~Simion and F.W.~Schmidt,
		Restricted permutations,
		\textit{European J. Combin.}, \textbf{6}~(1985), \mbox{383--406}.
		
		\bibitem{Stanley}
		R.P.~Stanley,
		Enumerative combinatorics, vol.~2,
		Cambridge University Press, \mbox{Cambridge, 1999}.
		
		\bibitem{Stembridge}
		J.R.~Stembridge,
		Enriched $P$-partitions,
		\textit{Trans. Amer. Math. Soc.}, \textbf{349}~(1997), \mbox{763--788}.
		
		
		\bibitem{sundaram1990cauchy}
		S.~Sundaram, The Cauchy identity for $\mathrm{Sp}(2n)$,
		\textit{J. Combin. Theory Ser. A}, \textbf{53}~(1990), \mbox{209--238}.
		
		\bibitem{West}
		J.~West,
		Permutations with forbidden subsequences and stack-sortable permutations,
		PhD~thesis, Massachusetts Institute of Technology,~1990.
		
		\bibitem{YanAlt}
		S.H.F.~Yan,
		On Wilf equivalence for alternating permutations,
		\textit{Electron. J.~Combin.}, \textbf{20}(3)~(2013), P58.
		
		\bibitem{YWZ}
		S.H.F.~Yan, L.~Wang, and R.D.P.~Zhou,
		On refinements of Wilf-equivalence for involutions,
		\textit{J.~Algebraic Combin.}, \textbf{58}~(2023), \mbox{69--94}.
		
		\bibitem{ZY}
		R.D.P.~Zhou and S.H.F.~Yan,
		Combinatorics of exterior peaks on pattern-avoiding symmetric transversals,
		\textit{Ann. Comb.}, \textbf{28}~(2024), \mbox{977--1002}.
		
		\bibitem{SetValued}
		R.D.P.~Zhou and S.H.F.~Yan,
		Equidistribution of set-valued statistics on standard Young tableaux and transversals,
		\textit{Adv. Appl. Math.}, \textbf{155}~(2024), Article~102669.
		
	\end{thebibliography}
	\end{document}